\documentclass[11pt, a4paper, reqno]{amsart}

\usepackage[margin=1.2in,marginparwidth=1.5cm,marginparsep=0.5cm]{geometry}
\usepackage{amsmath,amssymb,amsthm,mathtools}
\usepackage{xcolor}
\usepackage{comment}
\usepackage[foot]{amsaddr}
\usepackage[implicit=true,colorlinks=true,
  linkcolor=violet,citecolor=violet,urlcolor=violet]{hyperref}

\hypersetup{
  pdftitle={Gaussian fluctuations of measurable observables of stochastic partial differential equations},
  pdfauthor={Richard Li and Dionysis Milesis}
}
\allowdisplaybreaks[2]
\theoremstyle{plain}
\newtheorem{theorem}{Theorem}[section]
\newtheorem{lemma}[theorem]{Lemma}
\newtheorem{proposition}[theorem]{Proposition}
\newtheorem{corollary}[theorem]{Corollary}
\theoremstyle{remark}
\newtheorem{remark}[theorem]{Remark}
\numberwithin{equation}{section}

\newcommand{\E}{\mathbb E}
\newcommand{\PP}{\mathbb P}

\newcommand{\R}{\mathbb R}
\newcommand{\Z}{\mathbb Z}
\newcommand{\cF}{\mathcal F}
\newcommand{\cG}{\mathcal G}
\newcommand{\cN}{\mathcal N}
\newcommand{\ind}{\mathbf 1}
\newcommand{\dKol}{d_{\mathrm{Kol}}}

\DeclareMathOperator{\Var}{Var}
\DeclareMathOperator{\Cov}{Cov}
\DeclareMathOperator{\dist}{dist}
\DeclareMathOperator{\Lip}{Lip}

\makeatletter
\@namedef{subjclassname@2020}{\textup{2020 Mathematics Subject Classification}}
\makeatother

\begin{document}

\title[CLTs for measurable observables of SPDEs]
{Gaussian Fluctuations of Measurable Observables of Stochastic Partial Differential Equations}
\author[R.~Li and D.~Milesis]{Richard Li and Dionysis Milesis}

\address{Department of Mathematics and Statistics,
Boston University}

\email{rli2027@bu.edu}
\email{dmilesis@bu.edu}

\begin{abstract}
We prove quantitative central limit theorems for spatial averages of observables of solutions to the one-dimensional stochastic wave and heat equations. The Malliavin–Stein approach commonly used to study spatial averages of the solutions themselves does not readily extend to nonlinear observables without additional regularity assumptions. We develop a new approach that accommodates arbitrary measurable observables under only moment and nondegeneracy conditions. For the wave equation driven by Gaussian or pure-jump L\'evy space-time white noise, finite propagation allows us to apply Stein bounds for locally dependent random variables. For the heat equation driven by Gaussian space-time white noise, we localize the solution by restricting the noise to a neighborhood of each spatial block. We then quantify how smoothing the observable affects spatial averages. Combining this estimate with localization, we establish
Gaussian decay of the influence of distant noise on these averages and apply Stein bounds based on resampling. For both equations, we obtain the classical Berry–Esseen rate in Kolmogorov distance. We also apply our approach to the hyperbolic Anderson model driven by time-independent L\'evy white noise. The generality of our results allows the study of various spatial
statistics of the solutions, such as the lengths of their excursion sets.
\end{abstract}

\maketitle

\section{Introduction and main results}\label{sec:Intro}

Let $u(t,x)$ be a real-valued random-field solution to a
stochastic partial differential equation. For a Borel
function $\phi:\R\to\R$, consider the centered spatial integral
\begin{equation}\label{eq:F_R^phi}
 F_R^\phi(t):=\int_{-R}^R
 \bigl(\phi(u(t,x))-\E[\phi(u(t,x))]\bigr)\,dx.
\end{equation}
For fixed $t>0$, we are interested in the asymptotic
distribution of $F_R^\phi(t)$ as $R\to\infty$ and,
in particular, in the rate at which it converges in law to a
standard Gaussian random variable, after normalization. The choice of $\phi$ in \eqref{eq:F_R^phi} determines
which spatial statistic of the solution we study.
For instance, taking $\phi=\ind_A$ for a Borel set
$A\subseteq\R$ gives the centered Lebesgue measure of
$\{x\in[-R,R]:u(t,x)\in A\}$. The choice $A=(a,\infty)$
gives the length of the excursion set above
level $a$.

The asymptotic behavior of spatial integrals of solutions
to stochastic partial differential equations has received
considerable attention in recent years. Most of the work has focused on the identity observable $\phi(v)=v$. In this case, Huang, Nualart, and
Viitasaari \cite{HNV20} first proved a quantitative central limit theorem for the nonlinear stochastic heat equation driven by
Gaussian space-time white noise. Their pioneering work initiated a substantial line of
research that has since extended their result to, among
other settings, spatially correlated noise \cite{HNVZ20},
singular initial data \cite{KNP21}, fractional heat
equations \cite{ANTV22}, heat equations driven by
pure-jump L\'evy white noise \cite{LGW26} and wave
equations driven by various types of noise
\cite{DNZ20,BY24,BZ24,BZ26,BS26c}.

A natural question is whether similar results hold for
nonlinear observables of the solution and, if so, how
much regularity one needs to impose on $\phi$.
For the identity observable $\phi(v)=v$, much of the
aforementioned literature relies on representing the
spatial integral of the solution in terms of the
Malliavin divergence operator and subsequently applying
the Malliavin--Stein method \cite{NP12}. Extending this
approach to nonlinear observables typically requires
estimates on the Malliavin derivative of $\phi(u(t,x))$,
which in turn impose regularity requirements on $\phi$.
Already for the excursion length mentioned above,
this argument fails to apply to
$\phi=\ind_{(a,\infty)}$.

Nevertheless, there have been attempts to extend this
approach to certain nonlinear observables. For the
stochastic heat equation, Chen, Khoshnevisan, Nualart,
and Pu \cite{CKNP22,CKNP23} established central limit
theorems for Lipschitz and certain locally Lipschitz
observables. Obtaining rates of convergence, however,
presents additional difficulties even for sufficiently
regular observables, as the authors point out in the
discussion preceding Theorem~2.5 of \cite{CKNP23}.
These difficulties motivate the search for a general
approach to quantitative normal approximation that
imposes no regularity assumptions on $\phi$.

In this paper, we develop such an approach by combining
spatial localization with Stein's method. We apply our
approach to the one-dimensional stochastic wave and heat
equations and establish quantitative central limit
theorems for arbitrary Borel measurable observables
under suitable moment and nondegeneracy conditions.
More precisely, whenever the limiting variance is
positive, we obtain the classical Berry--Esseen rate
$R^{-1/2}$ in Kolmogorov distance under the moment
condition $\E|\phi(u(t,0))|^p<\infty$, with $p=3$
for the wave equations and some $p>4$ for the heat
equation.

The starting point of our approach is the observation
that applying a measurable function to a random field
preserves any independence between its restrictions to
disjoint spatial regions. This suggests studying how
the dependence between spatially separated parts of
the solution arises from the driving noise. To this
end, we partition the interval $[-R,R]$ into blocks
of length at most one and write $F_R^\phi(t)$ as a
sum of centered block integrals. Our aim is to determine
how much of the driving noise is needed to recover
each of these integrals.

For the stochastic wave equation, the answer follows
from the finite propagation of the solution. At time
$t$, the integral over a block is entirely determined
by the noise within spatial distance $t$ of that block.
Consequently, collections of blocks separated by more
than $2t$ give independent families of random variables,
irrespective of the choice of $\phi$. This allows us
to apply Stein's method for locally dependent random
variables \cite{CS04}. The same argument applies to
the hyperbolic Anderson model driven by time-independent
pure-jump L\'evy white noise, where the corresponding
dependence property follows from the Wiener--It\^o
chaos expansion of the solution.

For the stochastic heat equation, the heat kernel has
unbounded support, and the solution at any given spatial
point may depend on the noise arbitrarily far from that
point. Nevertheless, the Gaussian decay of the heat
kernel suggests that the contribution of the distant
noise should be small. We make this precise by
constructing approximations of the solution that depend
only on the noise in bounded spatial regions. The main
difficulty is to transfer these approximations to
measurable observables of the solution. To this end,
we prove a spatial smoothing estimate that bounds the
error in each block integral when a bounded Borel
observable is mollified. The bound depends on the
observable only through its supremum norm. Combining
this estimate with truncation and localization, we
approximate each block integral by its conditional
expectation given the noise in a neighborhood of the
block and thereby control the effect of resampling
distant parts of the noise.\\

\noindent\textbf{$\bullet$ Notation.} We write
\begin{equation}\label{eq:notation}
\sigma_{R,\phi}^2(t):=\Var(F_R^\phi(t)),
 \qquad
 M_{p,t,\phi}:=
 \E\left|\phi(u(t,0))-\E[\phi(u(t,0))]\right|^p.
\end{equation}
The Kolmogorov distance to the standard normal law is
\[
\dKol(X,\cN(0,1))=\sup_z|\PP(X\le z)-\PP(Z\leq z)|,
\]
where $Z\sim \cN(0,1)$.
For random variables we use $\|X\|_q=(\E|X|^q)^{1/q}$.
For functions we use  $\|f\|_\infty$ for the supremum norm
and $\Lip(f)$ for the Lipschitz constant.
We write $\R_+=[0,\infty)$, $\R_0=\R\setminus\{0\}$,
$\mathcal B(E)$ for the Borel $\sigma$-algebra of $E$ and
$\dist(E,F)=\inf_{x\in E,y\in F}|x-y|$, with
$\dist(x,F)=\dist(\{x\},F)$. Constants $C,c$ may vary
from line to line.

\subsection{The stochastic wave equation}\label{subsec:intro-wave}

We begin with the one-dimensional stochastic wave equation
\begin{equation}\label{eq:swe}
\begin{cases}
\partial_t^2u(t,x)
=
\partial_x^2u(t,x)
+b(u(t,x))
+\sigma(u(t,x))\dot\xi(t,x),
&(t,x)\in\R_+\times\R,\\
u(0,x)=1,\qquad \partial_tu(0,x)=0,
&x\in\R,
\end{cases}
\end{equation}
where $b,\sigma:\R\to\R$ are globally Lipschitz functions
with $\sigma(1)\neq0$, and $\dot\xi$ denotes either Gaussian
or pure-jump L\'evy space-time white noise. We specify both noises and their assumptions in
Section~\ref{subsec:spacetime-noises}. Then,
\eqref{eq:swe} admits a unique predictable mild solution satisfying
\begin{equation}\label{eq:wave-second-moment}
 \sup_{s\in[0,T],\,x\in\R}\E|u(s,x)|^2<\infty
 \qquad\text{for every }T>0.
\end{equation}
See \cite[Theorem~4.3.5]{DS26} for Gaussian white noise
and \cite[Theorem~1.1(a)]{BN16} for L\'evy white noise.
The mild solution satisfies the integral equation
\begin{equation}\label{eq:swe-mild-form}
\begin{aligned}
u(t,x)
=1&+\int_0^t\int_\R
G_{t-s}(x-y)b(u(s,y))\,dy\,ds\\
&+\int_0^t\int_\R
G_{t-s}(x-y)\sigma(u(s,y))\,\xi(ds,dy),
\end{aligned}
\end{equation}
where $G_t(x)=\frac12\ind_{\{|x|\leq t\}}$ is the one-dimensional wave kernel.

Both convolutions in \eqref{eq:swe-mild-form} involve the same
wave kernel. Its support confines the noise that can influence
$u(t,x)$ to the backward light cone
\begin{equation}\label{eq:cone}
 C_t(x):=\{(s,y)\in[0,t]\times\R:|x-y|\le t-s\}.
\end{equation}
This is known as the \emph{past light-cone property}. In particular,
for fixed $t>0$, the field $(u(t,x))_{x\in\R}$ is
\emph{$2t$-dependent} in the sense that, at time $t$, its restrictions to spatial sets
more than $2t$ apart are independent. The same is true
after applying any Borel function $\phi$. This observation allows us to apply a normal approximation theorem of Chen and Shao \cite{CS04} for \textit{$m$-dependent} random variables.

The constant initial conditions and translation invariance
of the noise give spatial stationarity by Picard
iteration (see \cite[Lemma~18]{Dal99} and
\cite[Lemma~5.3]{BZ26}). For every Borel function $\phi$
such that $\E|\phi(u(t,0))|^2<\infty$, the limiting
variance
\[
 v_{t,\phi}:=\lim_{R\to\infty}
 \frac{\sigma_{R,\phi}^2(t)}{2R}
\]
exists and admits the representation
\begin{equation}\label{eq:limiting-variance}
 v_{t,\phi}
 =\int_\R\Cov\bigl(\phi(u(t,0)),\phi(u(t,h))\bigr)\,dh,
\end{equation}
where the integral converges absolutely
(see Lemma~\ref{lem:wave-variance}). The following is our first main result.

\begin{theorem}\label{thm:swe}
Let $u$ be the mild solution to \eqref{eq:swe}.
Fix $t>0$ and let $\phi:\R\to\R$ be a Borel measurable
function such that
\[
 \E|\phi(u(t,0))|^p<\infty
 \qquad\text{for some }p\in(2,3].
\]
If $v_{t,\phi}>0$, then, for all sufficiently large $R$,
\[
 \dKol\left(
 \frac{F_R^\phi(t)}{\sigma_{R,\phi}(t)},\cN(0,1)
 \right)
 \le
 150(10m_t+1)^{p-1}
 \frac{M_{p,t,\phi}}{v_{t,\phi}^{p/2}}
 R^{1-p/2},
\]
where $m_t=\lfloor 2t\rfloor+1$.
\end{theorem}

At $p=3$ we obtain the Berry--Esseen rate $R^{-1/2}$.

\medskip
\noindent\textit{Comparison for the identity observable.}
Suppose first that $b=0$ and the noise is pure-jump L\'evy
white noise with L\'evy measure $\nu$. Write
$\kappa_q=\int_{\R_0}|z|^q\,\nu(dz)$. Under $0<\kappa_2<\infty$,
finiteness of $\kappa_p$ implies $\E|u(t,0)|^p<\infty$ for
$p\ge2$ by \cite[Eq. (1.7)--(1.8)]{BZ26}. We prove
$v_{t,\mathrm{id}}>0$ in Section~\ref{sec:wave}.

For $\sigma(v)=v$, Balan and Zheng \cite[Theorem~1.1(iii)]{BZ24} used the Malliavin-Stein method and
obtained the rate $R^{-(1-\frac{2}{p})}$ in Fortet--Mourier,
$1$-Wasserstein and Kolmogorov distances under
$\kappa_p+\kappa_{p/2}<\infty$ for some $p\in(2,4]$, in our
parametrization. For $2<p\le3$, Theorem~\ref{thm:swe} improves
the Kolmogorov rate to $R^{1-\frac{p}2}$ and removes the small-jump
condition $\int_{0<|z|\le1}|z|^{p/2}\,\nu(dz)<\infty$.

For the nonlinear stochastic wave equation without drift,
Balan and Zheng \cite[Theorem~1.2(iii)]{BZ26}, again using
the Malliavin--Stein method, obtained the rate $R^{-1/2}$
in $1$-Wasserstein distance under the assumption
$\kappa_4<\infty$. In the same setting,
Theorem~\ref{thm:swe} yields the classical Berry--Esseen
rate in Kolmogorov distance under the weaker assumption
$\kappa_3<\infty$. The distinction between the two distances matters here,
as it is in general more difficult to obtain the same
rate of convergence in Kolmogorov distance as in
Wasserstein distance within Stein's method. For example, the general inequality
$d_{\mathrm{Kol}}(F,\cN(0,1))\leq\sqrt{d_{\mathrm{Wass}}(F,\cN(0,1))}$
\cite[Proposition~1.2]{Ros11} gives only a Kolmogorov bound of
order $R^{-1/4}$ from a Wasserstein bound of order $R^{-1/2}$.
See also the discussion in \cite[Section~2.3]{BZ24}.

For Gaussian noise, the rate $R^{-1/2}$ holds in the stronger
total variation distance, both without drift
\cite[Theorem~1.1]{DNZ20} and with a nonlinear drift for twice
continuously differentiable $b,\sigma$ with bounded first and
second derivatives \cite[Theorem~1.3]{BS26b}. Our Kolmogorov
bound applies to globally Lipschitz coefficients under the
standing assumptions whenever $v_{t,\mathrm{id}}>0$.
We verify this positivity for $b=0$ in Section~\ref{sec:wave}.

\subsection{The hyperbolic Anderson model with time-independent
L\'evy white noise}
\label{subsec:intro-ham}
As an application, consider now the one-dimensional hyperbolic Anderson model
\begin{equation}\label{eq:ham}
\begin{cases}
\partial_t^2u(t,x)
=
\partial_x^2u(t,x)+u(t,x)\dot L_0(x),
&(t,x)\in\R_+\times\R,\\
u(0,x)=1,\qquad \partial_tu(0,x)=0,
&x\in\R,
\end{cases}
\end{equation}
where $\dot L_0$ denotes time-independent pure-jump
L\'evy white noise, whose precise definition is given
in Section~\ref{sec:prelim}.
We consider the Skorohod solution to \eqref{eq:ham},
defined through its Poisson-chaos expansion in
\cite[Section~2.2]{BG26}.

Balan and Garza \cite[Theorem~1.2]{BG26} proved a
qualitative central limit theorem for the identity
observable by estimating fourth cumulants of the
chaos components. To obtain quantitative results for
general Borel observables, we exploit the support of
the kernels in the chaos expansion. Each kernel vanishes
unless all its spatial arguments lie in $[x-t,x+t]$.
Consequently, as in the case of \eqref{eq:swe}, the
solution is $2t$-dependent. It is also strictly stationary
in space by \cite[Theorem~1.1]{BG26}. Hence, the same
representation \eqref{eq:limiting-variance} of the
limiting variance holds under the same second moment
assumption on $\phi(u(t,0))$
(see Lemma~\ref{lem:wave-variance}).

\begin{theorem}\label{thm:ham}
Let $u$ be the Skorohod solution to \eqref{eq:ham}.
Fix $t>0$ and let $\phi:\R\to\R$ be a Borel measurable
function such that
\[
 \E|\phi(u(t,0))|^p<\infty
 \qquad\text{for some }p\in(2,3].
\]
If $v_{t,\phi}>0$, then the bound in Theorem~\ref{thm:swe}
holds for all sufficiently large $R$.
\end{theorem}

For $\phi(v)=v$, we show in Section~\ref{sec:wave} that
$v_{t,\mathrm{id}}>0$. Thus, in this case, it suffices to
verify that $\E|u(t,0)|^p<\infty$ for some $p\in(2,3]$.

\subsection{The stochastic heat equation}
\label{subsec:intro-heat}

We now consider the one-dimensional stochastic heat equation
\begin{equation}\label{eq:she}
\begin{cases}
\displaystyle
\partial_tu(t,x)
=
\frac12\partial_x^2u(t,x)
+\sigma(u(t,x))\dot W(t,x),
&(t,x)\in\R_+\times\R,\\
u(0,x)=1,
&x\in\R,
\end{cases}
\end{equation}
where $\sigma:\R\to\R$ is globally Lipschitz with
$\sigma(1)\ne0$ and $\dot W$ is Gaussian space-time white noise.
By \cite[Theorem~4.3.1]{DS26} (see also \cite{Wal84}),
equation \eqref{eq:she} admits a unique predictable mild solution
satisfying
\[
 \sup_{s\in[0,T],\,x\in\R}\E|u(s,x)|^p<\infty
 \qquad\text{for every }T>0\text{ and }p\ge2.
\]
The mild solution satisfies the integral equation
\begin{equation}\label{eq:she-mild}
 u(t,x)=1+\int_0^t\int_\R
 p_{t-s}(x-y)\sigma(u(s,y))\,W(ds,dy),
\end{equation}
where $p_t(x) = (2\pi t)^{-1/2}e^{-x^2/(2t)}$ is the one-dimensional heat kernel.

To construct
finite-range approximations, Conus, Joseph, and Khoshnevisan
\cite[Section~4]{CJK13} restrict the stochastic convolution
to a neighborhood of each evaluation point and truncate the
Picard iteration. Here, we construct different approximations. In particular, we fix an interval $I$ and retain only
the noise within distance $r$ of $I$.
The resulting solution approximates $u(t,x)$ on $I$ with
$L^q(\Omega)$ error at most $C_{q,t}e^{-r^2/(2t)}$ for
$2\le q<\infty$ (Lemma~\ref{lem:heat-locality}).

For Lipschitz $\phi$ this estimate passes to $\phi(u(t,x))$
with an additional factor of $\Lip(\phi)$. For a bounded
Borel observable, we first mollify it to obtain a Lipschitz
function. The next theorem bounds the error this introduces
in the spatial integral.

For $\eta>0$, let $\chi_\eta(z)=(2\pi\eta^2)^{-1/2}
e^{-z^2/(2\eta^2)}$ denote the centered Gaussian density
with standard deviation $\eta$. For every bounded Borel
function $f:\R\to\R$, set $f_\eta:=f*\chi_\eta$.

\begin{theorem}\label{thm:spatial-smoothing}
Let $u$ be the mild solution to \eqref{eq:she}.
Fix $t>0$ and $q\in[2,\infty)$. There exists a constant
$C_{q,t}>0$ such that, for every bounded Borel function
$f:\R\to\R$, every interval $I$ of length at most one,
and every $\eta>0$,
\begin{equation}\label{eq:spatial-smoothing}
 \left\|\int_I
 \bigl[f(u(t,x))-f_\eta(u(t,x))\bigr]\,dx
 \right\|_q
 \le C_{q,t}\|f\|_\infty\eta^{1/2}.
\end{equation}
\end{theorem}

The estimate \eqref{eq:spatial-smoothing} shows that
spatial averaging gives a rate of approximation of order $\eta^{1/2}$ under mollification, uniformly over
all Borel functions bounded by one. Such a rate is
unavailable at a single spatial point. Take $f(z)=\cos(z/\eta)$ and $g(z)=\sin(z/\eta)$, for example. Gaussian
convolution gives $f_\eta=e^{-1/2}f$ and $g_\eta=e^{-1/2}g$.
For any real random variable $X$,
\[
 \|f(X)-f_\eta(X)\|_2^2+\|g(X)-g_\eta(X)\|_2^2
 =(1-e^{-1/2})^2.
\]
Thus the pointwise error fails to converge to zero uniformly
even over smooth functions bounded by one.

To prove Theorem~\ref{thm:spatial-smoothing}, we first estimate the
integral of $(f_\eta-f_{\sqrt2\eta})(u(t,x))$ over $I$.
On a short interval $[t-\delta,t]$, we freeze the coefficient
at $\sigma(u(t-\delta,x))$, as in \cite[Eq.~(6)]{SS16},
and restrict the noise to a neighborhood of $x$. Given the past, the approximation is Gaussian and has finite range of dependence.
Its Gaussian law controls the conditional mean of the integral.
The finite range of dependence controls the fluctuations about
this mean. We then sum over successive mollification scales to recover the integrand in \eqref{eq:spatial-smoothing}.

The solution to \eqref{eq:she} is strictly stationary in
space by Picard iteration (see \cite[Lemma~18]{Dal99}).
For the wave equations, finite propagation gives a covariance
with compact support. For the heat equation we prove Gaussian
decay instead. More precisely, if $\phi:\R\to\R$ is Borel
measurable and $\E|\phi(u(t,0))|^p<\infty$ for some $p>2$,
then Lemma~\ref{lem:heat-variance} gives constants $C,c>0$
such that
\begin{equation}\label{eq:heat-covariance-decay}
 \big|\Cov(\phi(u(t,0)),\phi(u(t,h)))\big|
 \le Ce^{-ch^2}
 \qquad\text{for every }h\in\R.
\end{equation}
In particular, the covariance is absolutely integrable
and the limiting variance $v_{t,\phi}$ exists and
admits the same representation
\eqref{eq:limiting-variance} as in the wave case.
\begin{theorem}\label{thm:she}
Let $u$ be the mild solution to \eqref{eq:she}.
Fix $t>0$ and let $\phi:\R\to\R$ be a Borel measurable
function such that
\begin{equation}\label{eq:heat-moment}
 \E|\phi(u(t,0))|^p<\infty
 \qquad\text{for some }p>4.
\end{equation}
If $v_{t,\phi}>0$,
then there exists $C>0$ such that, for all sufficiently large $R$,
\begin{equation}\label{eq:heat-rate}
 \dKol\left(
 \frac{F_R^\phi(t)}{\sigma_{R,\phi}(t)},\cN(0,1)
 \right)
 \le \frac{C}{\sqrt R}.
\end{equation}
\end{theorem}

\begin{remark}\label{rem:heat-weaker-moments}
Suppose that, in Theorem~\ref{thm:she}, we replace
\eqref{eq:heat-moment} by $\E|\phi(u(t,0))|^p<\infty$
for some $p\in(2,4]$.
If $v_{t,\phi}>0$,
then there exists $C>0$ such that
\begin{equation}\label{eq:she-weaker-moment}
 \dKol\left(
 \frac{F_R^\phi(t)}{\sigma_{R,\phi}(t)},\cN(0,1)
 \right)
 \le CR^{1-\frac{s}{2}}(\log R)^{(s-1)/2},
\end{equation}
for all sufficiently large $R$, where $s:=\min\{p,3\}$.
In particular, when $p\in[3,4]$, we recover the
classical Berry--Esseen rate up to a logarithmic
factor. We establish this bound in
Section~\ref{subsec:heat-clt}.
\end{remark}
\noindent\textit{Comparison with earlier work.}
For the identity observable, Huang, Nualart, and Viitasaari
\cite[Theorem~1.1]{HNV20} obtained the rate $R^{-1/2}$ in
total variation. Balan and Salins \cite[Theorem~1.5(i)]{BS26a}
obtained the same rate in the presence of a nonlinear drift,
assuming that both coefficients are twice continuously
differentiable with bounded first and second derivatives. For nonlinear observables, Chen, Khoshnevisan, Nualart,
and Pu established a central limit theorem for Lipschitz
functions \cite[Theorem~1.1]{CKNP22} and convergence in
total variation for Lipschitz and certain locally Lipschitz
functions \cite[Theorem~2.1]{CKNP23}, without specifying
a rate. Their quantitative result for nonlinear observables,
however, is restricted to the parabolic Anderson model
$\sigma(v)=v$. In this case, they obtained the rate
$R^{-1/2}$ in total variation for $\phi\in C^2(0,\infty)$
under moment conditions on $\phi$, $\phi'$ and $\phi''$
\cite[Theorem~2.5]{CKNP23}. In our case, Theorem~\ref{thm:she} gives the rate $R^{-1/2}$ in Kolmogorov
distance for \eqref{eq:she} with any globally Lipschitz
$\sigma$ satisfying $\sigma(1)\ne0$, without any regularity
assumption on $\phi$.\\

For monotone observables, the following corollary gives a simple sufficient condition for the positivity of the
limiting variance.

\begin{corollary}\label{cor:heat-monotone}
Let $u$ be the mild solution to \eqref{eq:she} and
fix $t>0$. Suppose that $\phi:\R\to\R$ is monotone
and satisfies $\E|\phi(u(t,0))|^p<\infty$ for some
$p>2$. If $\Var(\phi(u(t,0)))>0$, then
$v_{t,\phi}>0$.
\end{corollary}
For the identity observable $\phi(v)=v$, the positivity of the
limiting variance follows immediately from Corollary~\ref{cor:heat-monotone}. Indeed, by
\eqref{eq:she-mild}, the Wiener-It\^o isometry and spatial
stationarity,
\[
 \Var(u(t,0))
 =\int_0^t\E|\sigma(u(s,0))|^2
 \int_\R p_{t-s}(y)^2\,dy\,ds>0,
\]
since, by the Lipschitz continuity of $\sigma$ and
the $L^2(\Omega)$-continuity of the solution, $\E|\sigma(u(s,0))|^2\to
 |\sigma(1)|^2>0$ as $s\to 0$. Thus $v_{t,\mathrm{id}}>0$.

Returning to the excursion sets mentioned above, fix
$a\in\R$, take $\phi=\ind_{(a,\infty)}$ and let
\[
 \ell_R(a):=\int_{-R}^R\ind_{\{u(t,x)>a\}}\,dx
\]
be the length of the excursion set above level $a$
in $[-R,R]$. If $0<\PP(u(t,0)>a)<1$, then $\phi(u(t,0))$ has positive
variance, so Corollary~\ref{cor:heat-monotone} gives
$v_{t,\phi}>0$. Since $\phi$ is bounded,
Theorem~\ref{thm:she} gives, for all sufficiently large $R$,
\[
 \dKol\left(\frac{\ell_R(a)-2R\,\PP(u(t,0)>a)}
 {\sqrt{\Var(\ell_R(a))}},\cN(0,1)\right)
 \le \frac{C_{t,a}}{\sqrt R}.
\]

\medskip
\noindent\textbf{$\bullet$ Organization of the paper.}
Section~\ref{sec:prelim} describes the noises and recalls two
normal approximation bounds. Section~\ref{sec:wave} gives a
common proof for the wave equations. For the heat equation,
Section~\ref{subsec:heat-locality} derives the block approximation
using Theorem~\ref{thm:spatial-smoothing}, which we prove in
Section~\ref{subsec:spatial-smoothing}. Section~\ref{subsec:heat-clt}
establishes the variance formula and the normal approximation
bounds. Appendix \ref{app:inverse} proves an inverse-moment estimate for the noise coefficient of the stochastic heat equation used
in the proof of Theorem~\ref{thm:spatial-smoothing}.

\section{Preliminaries}\label{sec:prelim}

\subsection{Space-time white noises}
\label{subsec:spacetime-noises}

Let $W$ be an isonormal Gaussian process over $L^2(\R_+\times\R)$,
so $\E[W(f)W(g)]=\langle f,g\rangle_{L^2(\R_+\times\R)}$.
Let $N$ be a Poisson random measure on $\R_+\times\R\times\R_0$
with intensity $\Lambda(ds,dy,dz)=ds\,dy\,\nu(dz)$, where the
L\'evy measure $\nu$ satisfies
\begin{equation}\label{eq:m2}
 0<\kappa_2=\int_{\R_0}z^2\,\nu(dz)<\infty.
\end{equation}
For a Borel set $A$ of finite space-time measure, write
\[
 W(A)=W(\ind_A),
 \]
 and
 \[
L(A)=\int_{A\times\R_0}z\,\widetilde N(ds,dy,dz),
\]
where $ \widetilde N=N-\Lambda$ denotes the compensation of $N$.
The Poisson integral is defined in $L^2(\Omega)$ by \eqref{eq:m2}.

Throughout the paper, we use $\xi$ to denote either
$W$ or $L$ and set $q_W=1$ and $q_L=\kappa_2$.
For every square-integrable predictable integrand $H$
and every Borel set $D\subseteq\R_+\times\R$, we have
the isometry
\begin{equation}\label{eq:noise-isometry}
 \E\left|\int_D H(s,y)\,\xi(ds,dy)\right|^2
 =q_\xi\E\int_D|H(s,y)|^2\,ds\,dy.
\end{equation}
See \cite[Eq.~(2.2.3)]{DS26} for Gaussian white noise
and \cite[Eq.~(2.8)]{BZ26} for L\'evy white noise.

For a Borel set $D\subseteq\R_+\times\R$, let
\[
 \begin{aligned}
 \cG_W(D)&=\sigma\bigl(W(A): A\in\mathcal B(D),\
                         \operatorname{Leb}(A)<\infty\bigr),\\
 \cG_L(D)&=\sigma\bigl(N(B): B\in\mathcal B(D\times\R_0),\
                         \Lambda(B)<\infty\bigr).
 \end{aligned}
\]
We augment these $\sigma$-fields by the null sets of the underlying probability space. Whenever $\operatorname{Leb}(D\cap D')=0$,
the $\sigma$-fields $\cG_\xi(D)$ and $\cG_\xi(D')$ are independent.
This follows from Gaussian orthogonality for $W$ and independent
scattering of the Poisson random measure for $L$.

\subsection{Time-independent L\'evy white noise}
\label{subsec:time-independent-noise}

Let $N_0$ be a Poisson random measure on $\R\times\R_0$
with intensity measure $\Lambda_0(dy,dz)=dy\,\nu(dz)$,
where the L\'evy measure $\nu$ satisfies \eqref{eq:m2}.
Denote by $\widetilde N_0=N_0-\Lambda_0$ the corresponding
compensated Poisson random measure. For $h\in L^2(\R)$,
define
\begin{equation}\label{eq:time-independent-noise}
 L_0(h):=\int_{\R\times\R_0}
 h(y)z\,\widetilde N_0(dy,dz).
\end{equation}
Then $L_0$ is a centered noise with covariance
\[
 \E[L_0(h)L_0(g)]
 =\kappa_2\langle h,g\rangle_{L^2(\R)}.
\]

Analogously to the space-time case, for a Borel set
$A\subseteq\R$, we introduce the $\sigma$-field
\[
 \cG_0(A)
 :=\sigma\bigl(N_0(B): B\in\mathcal B(A\times\R_0),
                       \ \Lambda_0(B)<\infty\bigr),
\]
again augmented by the null sets of the underlying
probability space. By the independent scattering property
of $N_0$, the $\sigma$-fields $\cG_0(A)$ and $\cG_0(A')$
are independent whenever $\operatorname{Leb}(A\cap A')=0$.

All three driving noises are
invariant in law under spatial translations.

\subsection{Normal approximation via Stein's method}
\label{subsec:normal-approximation}

Let $(Y_i)_{i\in\mathcal J}$ be centered random variables
indexed by a finite set $\mathcal J\subseteq\Z$, and set
$S=\sum_{i\in\mathcal J}Y_i$ and $\tau^2=\Var(S)>0$.
We use the first bound for the wave equations and for
the localized blocks in Remark~\ref{rem:heat-weaker-moments}.
The second controls the effect of distant noise in
Theorem~\ref{thm:she}.

\medskip
\noindent\textbf{Local dependence.}
The family $(Y_i)_{i\in\mathcal J}$ is called \textit{$m$-dependent} if subfamilies indexed by
$A,B\subseteq\mathcal J$ are independent whenever $\dist(A,B)>m$.
In this case, if $\E|Y_i|^p<\infty$ for all $i$ and some
$p\in(2,3]$, Chen and Shao
\cite[Theorem~2.6]{CS04} give
\begin{equation}\label{eq:chen-shao}
 \dKol\left(\frac{S}{\tau},\cN(0,1)\right)
 \le
 \frac{75(10m+1)^{p-1}}{\tau^p}
 \sum_{i\in\mathcal J}\E|Y_i|^p.
\end{equation}

\medskip
\noindent\textbf{Resampling differences.}
Suppose that the $Y_i$ are measurable functionals of
a family $\mathbf W=(W_j)_{j\in\Z}$ of independent
random elements. Let $\mathbf W'$ be an independent
copy of $\mathbf W$ and denote by $\mathbf W^{\{j\}}$
the family obtained from $\mathbf W$ by replacing
$W_j$ with $W_j'$. For a measurable functional
$Y=Y(\mathbf W)$, define its resampling difference by
\[
 D_jY:=Y(\mathbf W)-Y(\mathbf W^{\{j\}}).
\]

Suppose that $Y_i\in L^4(\Omega)$ for every
$i\in\mathcal J$ and that, for some $C>0$ and
$\alpha>2$,
\begin{equation}\label{eq:resampling-decay}
 \|D_jY_i\|_4\le C(1+|j-i|)^{-\alpha},
 \qquad i\in\mathcal J,\ j\in\Z.
\end{equation}
Then
\begin{equation}\label{eq:resampling-clt}
 \dKol\left(\frac{S}{\tau},\cN(0,1)\right)
 \le C'\frac{|\mathcal J|^{1/2}}{\tau^2},
\end{equation}
where $C'$ depends only on $C$ and $\alpha$.
This follows from Cheng, Liu, Shao, and Xu
\cite[Lemma~3.5]{CLSX26}
with $d=1$, $s=2$, $p=p^*=4$ and
$\theta_p=\theta_{p^*}=4\alpha$. In our application to the stochastic heat equation,
we obtain the stronger estimate
\[
 \|D_jY_i\|_4\le Ce^{-c|j-i|^2},
\]
for some $C,c>0$, which implies
\eqref{eq:resampling-decay} for every $\alpha>2$.

\section{Finite propagation and stochastic wave equations}
\label{sec:wave}

\subsection{Finite-range dependence for the stochastic wave equation}
\label{subsec:wave-locality}

For a bounded Borel set $E\subseteq\R$, we extend
the definition of the backward light cone
\eqref{eq:cone} by setting
\begin{equation}\label{eq:set-cone}
 C_t(E):=\{(s,y)\in[0,t]\times\R:\dist(y,E)\le t-s\}.
\end{equation}
In particular, $C_t(\{x\})=C_t(x)$.  Joint measurability
in the following lemma allows us to integrate over $E$
after applying a Borel function.

\begin{lemma}\label{lem:wave-locality}
Let $u$ be the mild solution to \eqref{eq:swe}.
For every $t>0$ and bounded Borel set $E\subseteq\R$,
the random field $(u(t,x))_{x\in E}$ admits a
$\mathcal B(E)\otimes\cG_\xi(C_t(E))$-measurable
modification.
\end{lemma}

\begin{proof}
Set $\cG:=\cG_\xi(C_t(E))$. By the compact support of
the wave kernel and the nesting property
$C_s(y)\subseteq C_t(x)$ whenever $(s,y)\in C_t(x)$,
Picard iteration shows that $u(t,x)$ admits a
$\cG_\xi(C_t(x))$-measurable version. See
\cite[Section~6]{Dal09} for the Gaussian case and
\cite[Theorems~3.1 and~3.3, Remark~3.2]{Jim24}
for the L\'evy case. The same argument applies in
the presence of the Lipschitz drift $b$, since the
deterministic convolution involves the same wave kernel.
Since $C_t(x)\subseteq C_t(E)$ for $x\in E$, we may choose a
$\cG$-measurable version $Z_x$ of $u(t,x)$ for each $x\in E$. The original solution is continuous in $L^2(\Omega)$ by
\cite[Proposition~4.3.6]{DS26} in the Gaussian case and
\cite[Theorem~1.1(a)]{BN16} in the L\'evy case. Since
$\|Z_x-Z_y\|_2=\|u(t,x)-u(t,y)\|_2$, the field $(Z_x)_{x\in E}$
is continuous in probability. Applying
\cite[Theorem~A.1.3]{DS26} on $(\Omega,\cG,\PP|_{\cG})$
with compact state space $[-\infty,\infty]$ gives a
$\mathcal B(E)\otimes\cG$-measurable modification.
We set any infinite values equal to zero. This modification
and the original predictable solution are jointly measurable
on $E\times\Omega$ and agree almost surely for each fixed $x$.
Tonelli's theorem therefore gives equality
$dx\otimes d\PP$-almost everywhere.
\end{proof}

Let $E,F\subseteq\R$ be bounded Borel sets satisfying
$\dist(E,F)>2t$. Then the cones $C_t(E)$ and $C_t(F)$
are disjoint, so that the $\sigma$-fields
$\cG_\xi(C_t(E))$ and $\cG_\xi(C_t(F))$ are independent.
By Lemma~\ref{lem:wave-locality}, the random fields $(u(t,x))_{x\in E}$ and $(u(t,x))_{x\in F}$ are therefore independent. Moreover, by the joint
measurability in the same lemma, for every Borel
function $\phi$ such that $\E|\phi(u(t,0))|<\infty$,
the two families of integrals of $\phi(u(t,x))$
over Borel subsets of $E$ and $F$ are independent.

\subsection{Finite-range dependence for the hyperbolic Anderson model}
\label{subsec:ham-locality}

For \eqref{eq:ham}, finite propagation follows from the support
of the Poisson-chaos kernels.

Let $\mathcal H_0=L^2(\R\times\R_0,\Lambda_0)$ and denote
by $I_n$ the multiple Wiener--It\^o integral of order $n$
with respect to $\widetilde N_0$. The Skorohod solution
to \eqref{eq:ham} admits the Poisson-chaos expansion
(see \cite[Section~2.2]{BG26})
\begin{equation}\label{eq:ham-chaos}
 u(t,x)=1+\sum_{n\ge1}I_n(g_{n,x}),
\end{equation}
where $g_{n,x}$ is the symmetrization of
\begin{equation}\label{eq:ham-kernel}
 f_{n,x}(\mathbf y,\mathbf z)
 =
 \left(\prod_{j=1}^n z_j\right)
 \int_{0<s_1<\cdots<s_n<t}
 \prod_{j=1}^n
 G_{s_{j+1}-s_j}(y_{j+1}-y_j)\,d\mathbf s,
\end{equation}
with the convention $(s_{n+1},y_{n+1})=(t,x)$.

A nonzero contribution to \eqref{eq:ham-kernel} requires
$|y_{\ell+1}-y_\ell|\le s_{\ell+1}-s_\ell$ at every step.
In particular, for $1\le j\le n$,
\[
 |x-y_j|\le\sum_{\ell=j}^n|y_{\ell+1}-y_\ell|
 \le t-s_j\le t.
\]
Thus the expression in \eqref{eq:ham-kernel} vanishes
outside $([x-t,x+t]\times\R_0)^n$. This set is invariant
under permutations of the pairs $(y_j,z_j)$, so the same
holds for $g_{n,x}$. For a bounded
Borel set $E$, put $A_t(E)=\{y\in\R:\dist(y,E)\le t\}$.

\begin{lemma}\label{lem:ham-locality}
Let $u$ be the Skorohod solution to \eqref{eq:ham}.
For every $t>0$ and bounded Borel set $E\subseteq\R$,
the random field $(u(t,x))_{x\in E}$ admits a
$\mathcal B(E)\otimes\cG_0(A_t(E))$-measurable
modification.
\end{lemma}

\begin{proof}
Set $\cG:=\cG_0(A_t(E))$. For every $x\in E$
and $n\ge1$, the kernel $g_{n,x}$ is supported in
$(A_t(E)\times\R_0)^n$. Approximating $g_{n,x}$
by simple kernels with the same support restriction
and using the Wiener--It\^o isometry, we obtain a
$\cG$-measurable version of $I_n(g_{n,x})$.
Passing to the $L^2(\Omega)$ limit in
\eqref{eq:ham-chaos} gives a $\cG$-measurable
version $Z_x$ of $u(t,x)$. $(Z_x)_{x\in E}$ is also continuous
in $L^2(\Omega)$. To see this, notice that by \eqref{eq:ham-kernel}, $g_{n,x+h}(\mathbf y,\mathbf z)
 =g_{n,x}(y_1-h,\ldots,y_n-h,\mathbf z)$. Thus, by the Wiener--It\^o isometry and the strong
continuity of spatial translations in
$\mathcal H_0^{\otimes n}$,
\[
 \|I_n(g_{n,x+h})-I_n(g_{n,x})\|_2^2
 =n!\|g_{n,x+h}-g_{n,x}\|_{\mathcal H_0^{\otimes n}}^2
 \longrightarrow0
\]
as $h\to0$, for every $n\ge1$. Consequently, the
partial sums $S_N(x):=1+\sum_{n=1}^N I_n(g_{n,x})$, being a finite sum of continuous maps, are continuous in $L^2(\Omega)$. Moreover, by
orthogonality of the Poisson chaoses and translation
invariance,
\[
 \sup_{x\in E}\|Z_x-S_N(x)\|_2^2
 =\sum_{n>N}n!\|g_{n,0}\|_{\mathcal H_0^{\otimes n}}^2
 \longrightarrow0
\]
as $N\to\infty$, by the $L^2(\Omega)$ convergence
of \eqref{eq:ham-chaos} at $x=0$. Hence,
$x\mapsto Z_x$ is continuous in $L^2(\Omega)$
as a uniform limit of continuous maps, and
therefore continuous in probability. The conclusion follows by applying
\cite[Theorem~A.1.3]{DS26} as in the proof of
Lemma~\ref{lem:wave-locality}.
\end{proof}
Let $E,F\subseteq\R$ be bounded Borel sets satisfying
$\dist(E,F)>2t$. Then $A_t(E)$ and $A_t(F)$ are disjoint,
so that the $\sigma$-fields $\cG_0(A_t(E))$ and
$\cG_0(A_t(F))$ are independent.
By Lemma~\ref{lem:ham-locality}, the random fields $(u(t,x))_{x\in E}$ and $(u(t,x))_{x\in F}$ are therefore independent. As in
Section~\ref{subsec:wave-locality}, the same holds
for the two families of integrals of $\phi(u(t,x))$
over Borel subsets of $E$ and $F$ whenever $\phi$
is Borel measurable and $\E|\phi(u(t,0))|<\infty$.

\subsection{Limiting variance and normal approximation
for the two wave equations}
\label{subsec:wave-clt}
\begin{lemma}\label{lem:wave-variance}
Let $u$ be the solution to either \eqref{eq:swe}
or \eqref{eq:ham}. Fix $t>0$ and let $\phi:\R\to\R$
be Borel measurable with $\E|\phi(u(t,0))|^2<\infty$.
Then $v_{t,\phi}$ exists and is given by
\eqref{eq:limiting-variance}, where the integral
converges absolutely.
\end{lemma}
\begin{proof}
Taking $E=\{0\}$ and $F=\{h\}$ in the preceding
two subsections, we see that, for both wave equations,
$u(t,0)$ and $u(t,h)$ are independent whenever $|h|>2t$.
For all $h$, stationarity and Cauchy--Schwarz give
\[
 \big|\Cov\bigl(\phi(u(t,0)),\phi(u(t,h))\bigr)\big|
 \le\Var(\phi(u(t,0)))<\infty.
\]
The covariance is therefore absolutely integrable. By Fubini's theorem and stationarity,
\begin{equation}\label{eq:stationary-variance}
 \begin{aligned}
 \frac{\sigma_{R,\phi}^2(t)}{2R}
 &=\frac{1}{2R}\int_{-R}^R\int_{-R}^R
 \Cov\bigl(\phi(u(t,x)),\phi(u(t,y))\bigr)\,dy\,dx\\
 &=\int_\R\left(1-\frac{|h|}{2R}\right)_+
 \Cov\bigl(\phi(u(t,0)),\phi(u(t,h))\bigr)\,dh.
 \end{aligned}
\end{equation}
Taking $R\to\infty$ and using dominated convergence gives \eqref{eq:limiting-variance}.
\end{proof}

\begin{proof}[Proof of Theorems~\ref{thm:swe} and~\ref{thm:ham}]
Since $v_{t,\phi}>0$, Lemma~\ref{lem:wave-variance} gives
$\sigma_{R,\phi}^2(t)\ge Rv_{t,\phi}$ for all sufficiently
large $R$.

Partition $[-R,R]$ into $n=\lceil2R\rceil$ consecutive unit
intervals $I_i$, shortening the last one if necessary. Write
\[
 F_R^\phi(t)=\sum_{i=1}^nY_i,\qquad
 Y_i=\int_{I_i}\bigl(\phi(u(t,x))-\E[\phi(u(t,0))]\bigr)\,dx.
\]
Set $m_t=\lfloor2t\rfloor+1$. If two sets of indices $A,B$
satisfy $\dist(A,B)>m_t$, then
\[
 \dist\left(\bigcup_{i\in A}I_i,\bigcup_{j\in B}I_j\right)
 \ge\dist(A,B)-1\ge m_t>2t.
\]
Thus $(Y_i)_{i=1}^n$ is $m_t$-dependent. By Minkowski's
inequality and spatial stationarity,
$\|Y_i\|_p\le |I_i|M_{p,t,\phi}^{1/p}$, where $M_{p,t,\phi}$
is defined in \eqref{eq:notation}. Consequently,
\[
 \sum_{i=1}^n\E|Y_i|^p
 \le M_{p,t,\phi}\sum_{i=1}^n |I_i|^p\le 2RM_{p,t,\phi}.
\]
Applying \eqref{eq:chen-shao} and using $\sigma_{R,\phi}^2(t)\geq Rv_{t,\phi}$ gives
\[
 \dKol\left(\frac{F_R^\phi(t)}{\sigma_{R,\phi}(t)},\cN(0,1)\right)
 \le 75(10m_t+1)^{p-1}\frac{2RM_{p,t,\phi}}{(Rv_{t,\phi})^{p/2}}.
\]
\end{proof}
\medskip
\noindent\textit{Positivity of the limiting variance
for the identity observable.}
For \eqref{eq:swe} with $b\equiv0$, the mild formulation
\eqref{eq:swe-mild-form}, the isometry
\eqref{eq:noise-isometry}, and spatial stationarity give
\[
 \Cov(u(t,0),u(t,h))
 =q_\xi\int_0^t\E|\sigma(u(s,0))|^2
 \int_\R G_{t-s}(y)G_{t-s}(h-y)\,dy\,ds.
\]
Since $\int_\R G_r(y)\,dy=r$, integrating both sides
over $h\in\R$ gives
\[
 v_{t,\mathrm{id}}
 =q_\xi\int_0^t(t-s)^2
 \E|\sigma(u(s,0))|^2\,ds.
\]
The isometry and \eqref{eq:wave-second-moment} give
$\|u(s,0)-1\|_2^2\le C_t\int_0^s(s-r)\,dr$.
Since $\sigma$ is Lipschitz, $\E|\sigma(u(s,0))|^2$
therefore tends to $|\sigma(1)|^2>0$ as $s\to 0$.
This proves $v_{t,\mathrm{id}}>0$.

For \eqref{eq:ham}, the first chaos alone gives a positive
lower bound. Indeed, by \eqref{eq:ham-kernel}, each $g_{n,x}$
is $\prod_{j=1}^n z_j$ times a nonnegative function of the
spatial variables. Thus $g_{n,0}g_{n,h}\ge0$ pointwise.
Since $g_{1,x}(y,z)=z(t-|x-y|)_+/2$, orthogonality and
the Wiener--It\^o isometry give
\[
 \begin{aligned}
 \Cov(u(t,0),u(t,h))
 &=\sum_{n\ge1}n!
 \langle g_{n,0},g_{n,h}\rangle_{\mathcal H_0^{\otimes n}}\\
 &\ge\langle g_{1,0},g_{1,h}\rangle_{\mathcal H_0}=\kappa_2\int_\R
 \frac{(t-|y|)_+}{2}
 \frac{(t-|h-y|)_+}{2}\,dy.
 \end{aligned}
\]
Integrating over $h\in\R$ and using Tonelli's theorem,
we obtain
\[
 v_{t,\mathrm{id}}
 \ge\kappa_2\left(
 \int_\R\frac{(t-|y|)_+}{2}\,dy
 \right)^2
 =\frac{\kappa_2t^4}{4}>0.
\]

\section{Spatial localization and smoothing for the stochastic heat equation}
\label{sec:heat}

We now treat the stochastic heat equation. Fix $t>0$. We need to control the influence of distant noise
on two quantities. For the normal approximation, we need to approximate
the integral of $\phi(u(t,x))$ over a block using
only the noise in a neighborhood of that block.
For the limiting variance representation, we need
to establish the decay of
$\Cov(\phi(u(t,0)),\phi(u(t,h)))$ as $|h|\to\infty$.
Both arguments rely on the same localization estimate
for the solution.

\subsection{Localization of the solution and the block integrals}
\label{subsec:heat-locality}

For a bounded interval $D\subseteq\R$, let $u^D$ solve
\begin{equation}\label{eq:localized-heat}
 u^D(s,x)
 =
 1+\int_0^s\int_D
 p_{s-v}(x-y)\sigma(u^D(v,y))\,W(dv,dy).
\end{equation}
The coefficient $\ind_D(y)\sigma(z)$ satisfies the same
Lipschitz and growth bounds in $z$ as $\sigma$, uniformly in
$y$, $D$. Thus \cite[Theorem~4.3.1 and Proposition~4.3.2]{DS26}
give existence and uniqueness and, for $w=u,u^D$ and $q\ge2$,
\begin{equation} \label{eq:heat-moment-bounds}
 \sup_{s\le t,\,x\in\R}\|w(s,x)\|_q\le C_{q,t},
\end{equation}
and
\begin{equation}\label{eq:heat-increments}
 \|w(s,y)-w(r,x)\|_q^2\le C_{q,t}(|s-r|^{1/2}+|y-x|)
\end{equation}
for $r,s\in[0,t]$ and $x,y\in\R$, independently of $D$.

The following lemma quantifies the error introduced
by restricting the driving noise to $D$. As one would
expect from the Gaussian decay of the heat kernel, this
error decreases exponentially in the squared distance
from the observation point to the complement of $D$.

\begin{lemma}\label{lem:heat-locality}
Let $D\subseteq\R$ be a bounded interval and let $u^D$
be the solution to \eqref{eq:localized-heat}. For every
$2\le q<\infty$, there exists a constant $C_{q,t}>0$,
independent of $D$, such that, for all $x\in D$,
\begin{equation}\label{eq:heat-localization}
 \|u(t,x)-u^D(t,x)\|_q
 \le C_{q,t}
 e^{-\tfrac{\dist(x,D^c)^2}{2t}}.
\end{equation}
Moreover, the random field $(u^D(t,x))_{x\in\R}$
admits a $\mathcal B(\R)\otimes
\cG_W([0,t]\times D)$-measurable modification.
\end{lemma}

\begin{proof}
For $s\in[0,t]$ and $x\in\R$, set
$E(s,x):=\|u(s,x)-u^D(s,x)\|_q^2$. Subtracting
\eqref{eq:localized-heat} from \eqref{eq:she-mild} and applying
the Burkholder--Davis--Gundy and Minkowski inequalities gives
\begin{align*}
 E(s,x)
 &\le C_q\int_0^s\int_\R p_{s-v}(x-y)^2
 \|\sigma(u(v,y))-\ind_D(y)\sigma(u^D(v,y))\|_q^2\,dy\,dv\\
 &\le C_{q,t}\int_0^s\int_\R p_{s-v}(x-y)^2
 \bigl(E(v,y)+\ind_{D^c}(y)\bigr)\,dy\,dv.
\end{align*}
For the second inequality, we used that, for $y\in D$,
$\|\sigma(u(v,y))-\sigma(u^D(v,y))\|_q^2
\le\Lip(\sigma)^2 E(v,y)$,
whereas for $y\in D^c$, the linear growth of $\sigma$
and \eqref{eq:heat-moment-bounds} give
$\|\sigma(u(v,y))\|_q^2
\le C(1+\|u(v,y)\|_q^2)\le C_{q,t}$.

We adapt the weighted norm in \cite[Eqs.~(4.13)--(4.15)]{CJK13}
by including the spatial weight $e^{\theta d_D(x)}$, where
$d_D(x):=\dist(x,D^c)$. For $\lambda>0$ and $\theta\ge0$, set
\[
 \mathcal N_{\lambda,\theta}
 :=
 \sup_{\substack{0\le s\le t, x\in\R}}
 e^{-\lambda s+\theta d_D(x)}E(s,x).
\]
Since $D$ is bounded, so is $d_D$, and hence
$\mathcal N_{\lambda,\theta}<\infty$ by
\eqref{eq:heat-moment-bounds}. Since $d_D$ is $1$-Lipschitz and vanishes on $D^c$, multiplying
by $e^{-\lambda s+\theta d_D(x)}$ gives
\begin{align*}
 &e^{-\lambda s+\theta d_D(x)}E(s,x)\\
 &\quad\le C_{q,t}\int_0^s\int_\R
 e^{-\lambda(s-v)+\theta|x-y|}p_{s-v}(x-y)^2
 e^{-\lambda v+\theta d_D(y)}
 \bigl(E(v,y)+\ind_{D^c}(y)\bigr)\,dy\,dv\\
 &\quad\le C_{q,t}(\mathcal N_{\lambda,\theta}+1)
 \int_0^t e^{-\lambda r}
 \int_\R p_r(z)^2e^{\theta|z|}\,dz\,dr.
\end{align*}

Using $e^{\theta|z|}\le e^{\theta z}+e^{-\theta z}$
and completing the square in the exponent, we have
\begin{align*}
 \int_\R p_r(z)^2e^{\theta|z|}\,dz
 &\le \frac{1}{\pi r}
 \int_\R e^{-z^2/r+\theta z}\,dz\\
 &=\frac{e^{\theta^2r/4}}{\pi r}
 \int_\R e^{-(z-\theta r/2)^2/r}\,dz
 =\frac{e^{\theta^2r/4}}{\sqrt{\pi r}}.
\end{align*}
Consequently, taking the supremum over $s\in[0,t]$
and $x\in\R$, we obtain, for $\lambda>\theta^2/4$,
\begin{align*}
 \mathcal N_{\lambda,\theta}
 &\le C_{q,t}(\mathcal N_{\lambda,\theta}+1)
 \int_0^t e^{-(\lambda-\theta^2/4)r}r^{-1/2}\,dr\\
 &\le C_{q,t}
 \left(\lambda-\frac{\theta^2}{4}\right)^{-1/2}
 (\mathcal N_{\lambda,\theta}+1),
\end{align*}
where $C_{q,t}$ is independent of $\lambda$, $\theta$
and $D$.

Choose $\lambda=\lambda_0+\theta^2/4$, with $\lambda_0$ large
enough that $C_{q,t}\lambda_0^{-1/2}\le1/2$, independently of
$\theta$ and $D$. Then
$\mathcal N_{\lambda,\theta}\le(\mathcal N_{\lambda,\theta}+1)/2$,
so $\mathcal N_{\lambda,\theta}\le1$. In particular, for every $\theta\ge 0$,
\[
 E(t,x)\le C_{q,t}e^{\frac{\theta^2t}{4}-\theta d_D(x)}.
\]
Taking $\theta=2d_D(x)/t$ yields
$E(t,x)\le C_{q,t}e^{-d_D(x)^2/t}$. Taking square roots
proves \eqref{eq:heat-localization}.

Finally, Picard iteration gives a $\cG_W([0,t]\times D)$-measurable
version of $u^D(t,x)$ for each $x$. By \eqref{eq:heat-increments},
these versions form a field continuous in probability. We obtain
the jointly measurable modification from \cite[Theorem~A.1.3]{DS26}
as in the proof of Lemma~\ref{lem:wave-locality}.
\end{proof}
For a bounded interval $I\subseteq\R$ and $r>0$,
write $I^{+r}:=\{y\in\R:\dist(y,I)\le r\}$.
Applying Lemma~\ref{lem:heat-locality} with $D=I^{+r}$
and noting that $\dist(x,D^c)\ge r$ for every $x\in I$,
we obtain
\begin{equation}\label{eq:heat-localization-interval}
 \sup_{x\in I}\|u(t,x)-u^{I^{+r}}(t,x)\|_q
 \le C_{q,t}e^{-\frac{r^2}{2t}}.
\end{equation}
\medskip
\noindent\textit{Localization of block integrals.}
For a Borel function $\phi$ with $\E|\phi(u(t,0))|<\infty$,
an interval $I$ of length at most one and $r\ge1$, set
\begin{equation}\label{eq:blocks}
 \begin{aligned}
 X(I)&:=\int_I\bigl(\phi(u(t,x))-\E[\phi(u(t,0))]\bigr)\,dx,\\
 X^{(r)}(I)&:=\E[X(I)\mid\cG_W([0,t]\times I^{+r})].
 \end{aligned}
\end{equation}
Resampling the noise outside $[0,t]\times I^{+r}$ leaves
$X^{(r)}(I)$ unchanged. To control the effect of this
resampling on $X(I)$, we estimate the difference between
$X(I)$ and $X^{(r)}(I)$.

\begin{proposition}\label{prop:block-approximation}
Let $\phi:\R\to\R$ be Borel measurable with
$\E|\phi(u(t,0))|^p<\infty$ for some $p>2$.
For every $2\le q<p$ there exist $C,c>0$ such that, for
every interval $I$ of length at most one and every $r\ge1$,
\begin{equation}\label{eq:block-approximation}
 \|X(I)-X^{(r)}(I)\|_q\le Ce^{-cr^2}.
\end{equation}
\end{proposition}

\begin{proof}
Set $\cG=\cG_W([0,t]\times I^{+r})$.
For $M\ge1$ and $\eta>0$, let
\[
 \phi_M:=(-M)\vee(\phi\wedge M),
 \qquad
 \phi_{M,\eta}:=\phi_M*\chi_\eta,
\]
where $M$ and $\eta$ will be chosen below as functions
of $r$.

By Lemma~\ref{lem:heat-locality}, the integral
$\int_I\phi_{M,\eta}(u^{I^{+r}}(t,x))\,dx$ admits a
$\cG$-measurable version. Consequently, setting
\[
 Z:=\int_I\bigl(\phi(u(t,x))
 -\phi_{M,\eta}(u^{I^{+r}}(t,x))\bigr)\,dx,
\]
we have, by \eqref{eq:blocks}, 
\[
X(I)-X^{(r)}(I)=Z-\E[Z\mid\cG].
\]
By the triangle inequality and conditional
Jensen's inequality, $\|X(I)-X^{(r)}(I)\|_q\le2\|Z\|_q$. We decompose the error into the contributions from
truncation, mollification and localization. By the
triangle inequality,
\begin{equation}\label{eq:block-comparison}
 \begin{aligned}
 \|X(I)-X^{(r)}(I)\|_q
 &\le2\left\|\int_I
 (\phi-\phi_M)(u(t,x))\,dx\right\|_q\\
 &\quad+2\left\|\int_I
 (\phi_M-\phi_{M,\eta})(u(t,x))\,dx\right\|_q\\
 &\quad+2\left\|\int_I
 \bigl(\phi_{M,\eta}(u(t,x))
 -\phi_{M,\eta}(u^{I^{+r}}(t,x))\bigr)\,dx
 \right\|_q.
 \end{aligned}
\end{equation}

For the truncation error, note that $|\phi(z)-\phi_M(z)|^q
 \le|\phi(z)|^q\ind_{\{|\phi(z)|>M\}}
 \le M^{q-p}|\phi(z)|^p$. Hence, by Minkowski's inequality, spatial stationarity
and the fact that $|I|\le1$,
\begin{align*}
 \left\|\int_I
 (\phi-\phi_M)(u(t,x))\,dx\right\|_q
 &\le\|\phi(u(t,0))-\phi_M(u(t,0))\|_q\\
 &\le M^{-(p-q)/q}
 \bigl(\E|\phi(u(t,0))|^p\bigr)^{1/q}.
\end{align*}

For the localization error, we use the Lipschitz
continuity of the mollified observable. Since
$\phi_{M,\eta}'=\phi_M*\chi_\eta'$, we have
\[
 \Lip(\phi_{M,\eta})
 \le\|\phi_M\|_\infty\|\chi_\eta'\|_{L^1(\R)}
 \le CM\eta^{-1}.
\]
Thus, by Minkowski's inequality and
\eqref{eq:heat-localization-interval},
\begin{align*}
 &\left\|\int_I
 \bigl(\phi_{M,\eta}(u(t,x))
 -\phi_{M,\eta}(u^{I^{+r}}(t,x))\bigr)\,dx
 \right\|_q\\
 &\quad\le CM\eta^{-1}
 \int_I\|u(t,x)-u^{I^{+r}}(t,x)\|_q\,dx
 \le CM\eta^{-1}e^{-\frac{r^2}{2t}}.
\end{align*}

It remains to estimate the mollification error.
Since $\phi_M$ is only assumed to be bounded and
Borel measurable, we cannot in general control this
error uniformly at each spatial point. Instead, we
apply Theorem~\ref{thm:spatial-smoothing}, which we
prove in the next subsection. Since
$\|\phi_M\|_\infty\le M$, we obtain
\[
 \left\|\int_I
 (\phi_M-\phi_{M,\eta})(u(t,x))\,dx
 \right\|_q
 \le CM\eta^{1/2}.
\]

Substituting these three estimates into
\eqref{eq:block-comparison}, we obtain
\[
 \|X(I)-X^{(r)}(I)\|_q
 \le C\left(
 M^{-(p-q)/q}
 +M\eta^{1/2}
 +M\eta^{-1}e^{-\frac{r^2}{2t}}
 \right).
\]
Taking $\eta=e^{-r^2/(3t)}$ makes the last two terms
equal to $Me^{-r^2/(6t)}$. With $M=e^{r^2/(12t)}$,
we obtain
\[
 \|X(I)-X^{(r)}(I)\|_q
 \le C\left(
 e^{-\frac{p-q}{12qt}r^2}
 +e^{-\frac{r^2}{12t}}
 \right).
\]
Since $q<p$, this proves \eqref{eq:block-approximation}.
\end{proof}
Under the assumptions of Proposition~\ref{prop:block-approximation},
the moment bound for the blocks themselves also holds at
$q=p$. Indeed, for $2\le q\le p$ and $r\ge1$, conditional
Jensen's inequality, Minkowski's inequality and stationarity give
\begin{equation}\label{eq:heat-block-moments}
 \sup_{|I|\le1}\|X^{(r)}(I)\|_q
 \le\sup_{|I|\le1}\|X(I)\|_q
 \le2\|\phi(u(t,0))\|_q<\infty.
\end{equation}

\subsection{Spatial smoothing}
\label{subsec:spatial-smoothing}

We now prove Theorem~\ref{thm:spatial-smoothing}, which
we used to estimate the mollification error in
Proposition~\ref{prop:block-approximation}.
For a bounded Borel function $f$, put
$g_\eta=f_\eta-f_{\sqrt2\eta}$ and $\eta_j=2^{-j/2}\eta$.
Since $\sqrt2\eta_j=\eta_{j-1}$ for $j\ge1$,
\begin{equation}\label{eq:telesc-decreasing}
 f_{\eta_N}-f_\eta=\sum_{j=1}^N g_{\eta_j}.
\end{equation}
We first estimate the spatial integral of $g_\eta(u(t,x))$
at a single scale. We then sum over scales and let
$N\to\infty$ for continuous $f$. An approximation argument gives the result for bounded Borel $f$.

\medskip
\noindent\textit{Freezing the noise coefficient.}
Following Sanz-Sol\'e and S\"u{\ss} \cite[Eq.~(6)]{SS16},
we freeze the coefficient at $\sigma(u(t-\delta,x))$ on
$[t-\delta,t]$. To obtain finite-range dependence conditional on
the past, we also restrict the terminal convolution to
$[x-\rho,x+\rho]$. For $0<\delta<t/2$ and $\rho>0$, set
\begin{equation}\label{eq:localized-frozen}
 u_{\delta,\rho}(t,x):=m_x+a_xG_{\delta,\rho}(x),
\end{equation}
where
\[
 m_x:=1+\int_0^{t-\delta}\int_\R
 p_{t-s}(x-y)\sigma(u(s,y))\,W(ds,dy),
 \qquad
 a_x:=\sigma(u(t-\delta,x)),
\]
and
\[
 G_{\delta,\rho}(x)
 :=\int_{t-\delta}^t\int_{|x-y|\le\rho}
 p_{t-s}(x-y)\,W(ds,dy).
\]
Let $\cF:=\cG_W([0,t-\delta]\times\R)$.
The fields $m$ and $a$ are $\cF$-measurable,
whereas $G_{\delta,\rho}$ is a centered Gaussian
field independent of $\cF$. Moreover, since
$G_{\delta,\rho}(x)$ depends only on the white noise
restricted to $[t-\delta,t]\times[x-\rho,x+\rho]$,
the field $G_{\delta,\rho}$ is \textit{$2\rho$-dependent},
in the sense of
Subsection~\ref{subsec:intro-wave}. Throughout the present subsection, we use jointly measurable
versions of these fields. Their
existence follows from \cite[Theorem~A.1.3]{DS26},
as in the proof of Lemma~\ref{lem:heat-locality},
since all three fields are continuous in $L^2(\Omega)$
by \eqref{eq:heat-increments}, the Lipschitz continuity
of $\sigma$, and the isometry \eqref{eq:noise-isometry}.

The next lemma bounds the error between the solution and the freezing approximation. We write $\vartheta_{\delta,\rho}:=\E[G_{\delta,\rho}(x)^2]$.

\begin{lemma}\label{lem:freezing}
For every $q\in[2,\infty)$, there exists a constant
$C_{q,t}>0$ such that, for every $0<\delta<t/2$
and $\rho>0$,
\begin{equation}\label{eq:localized-freeze-error}
 \sup_{x\in\R}
 \|u(t,x)-u_{\delta,\rho}(t,x)\|_q
 \le C_{q,t}
 \left(\delta^{1/2}
 +\delta^{1/4}e^{-\rho^2/(4\delta)}\right).
\end{equation}
Moreover, there exists $c>0$ such that, for every
$0<\delta<t/2$ and $\rho\ge\sqrt{\delta}$,
\begin{equation}\label{eq:terminal-variance-lower}
 \vartheta_{\delta,\rho}\ge c\sqrt{\delta}.
\end{equation}
\end{lemma}

\begin{proof}
Subtracting \eqref{eq:localized-frozen} from
\eqref{eq:she-mild}, we obtain
\[
 \begin{aligned}
 &u(t,x)-u_{\delta,\rho}(t,x)\\
 &\quad=\int_{t-\delta}^t\int_\R p_{t-s}(x-y)
 \bigl(\sigma(u(s,y))
 -\ind_{\{|x-y|\le\rho\}}\sigma(u(t-\delta,x))\bigr)
 \,W(ds,dy).
 \end{aligned}
\]
If $|x-y|\le\rho$, then, by the Lipschitz continuity
of $\sigma$ and \eqref{eq:heat-increments},
\[
 \|\sigma(u(s,y))-\sigma(u(t-\delta,x))\|_q^2
 \le C_{q,t}
 \bigl((s-t+\delta)^{1/2}+|y-x|\bigr).
\]
On the other hand, if $|x-y|>\rho$, the linear growth
of $\sigma$ and \eqref{eq:heat-moment-bounds}
give $\|\sigma(u(s,y))\|_q^2\le C_{q,t}$.

Consequently, by the Burkholder--Davis--Gundy and
Minkowski inequalities,
\[
 \begin{aligned}
 &\|u(t,x)-u_{\delta,\rho}(t,x)\|_q^2\\
 &\quad\le C_q\int_{t-\delta}^t\int_\R
 p_{t-s}(x-y)^2
 \|\sigma(u(s,y))
 -\ind_{\{|x-y|\le\rho\}}\sigma(u(t-\delta,x))\|_q^2
 \,dy\,ds\\
 &\quad\le C_{q,t}\int_{t-\delta}^t\int_\R
 p_{t-s}(x-y)^2
 \bigl((s-t+\delta)^{1/2}+|y-x|
 +\ind_{\{|x-y|>\rho\}}\bigr)\,dy\,ds\\
 &\quad\le C_{q,t}
 \left(
 \delta^{1/2}\int_0^\delta
 \|p_r\|_{L^2(\R)}^2\,dr
 +\int_0^\delta\int_\R |z|p_r(z)^2\,dz\,dr
 +\int_0^\delta\int_{|z|>\rho}p_r(z)^2\,dz\,dr
 \right)\\
 &\quad\le C_{q,t}
 \left(\delta+\int_0^\delta
 r^{-1/2}e^{-\rho^2/(2r)}\,dr\right)\\
 &\quad\le C_{q,t}
 \left(\delta+\delta^{1/2}e^{-\rho^2/(2\delta)}\right),
 \end{aligned}
\]
where we have used the heat kernel estimates
$\|p_r\|_{L^2(\R)}^2=(4\pi r)^{-1/2}$,
$\int_\R |z|p_r(z)^2\,dz=1/(2\pi)$, and $\int_{|z|>\rho}p_r(z)^2\,dz
 \le (2\pi r)^{-1/2}e^{-\rho^2/(2r)}$. Taking square roots and the supremum over $x\in\R$
proves \eqref{eq:localized-freeze-error}.

Finally, by the isometry \eqref{eq:noise-isometry},
\[
 \begin{aligned}
 \vartheta_{\delta,\rho}
 &=\int_0^\delta\int_{|z|\le\rho}p_r(z)^2\,dz\,dr\\
 &=\frac{1}{2\pi}\int_0^\delta r^{-1/2}
 \int_{-\rho/\sqrt r}^{\rho/\sqrt r}e^{-w^2}\,dw\,dr\ge\frac{1}{2\pi}\int_0^\delta r^{-1/2}\,dr
 \int_{-1}^1e^{-w^2}\,dw=c\sqrt{\delta},
 \end{aligned}
\]
where we used that $\rho/\sqrt r\ge1$
for every $r\in(0,\delta]$ whenever
$\rho\ge\sqrt{\delta}$.
This proves \eqref{eq:terminal-variance-lower}.
\end{proof}

We now apply \eqref{eq:localized-frozen} to estimate the integral of $g_\eta(u(t,x))$.

\begin{lemma}\label{lem:one-scale}
Fix $q\in[2,\infty)$. There exists a constant
$C_{q,t}>0$ such that, for every bounded Borel
measurable function $f:\R\to\R$, every interval
$I\subseteq\R$ of length at most one, and every
$\eta>0$,
\begin{equation}\label{eq:one-scale}
 \left\|\int_I
 \bigl(f_\eta(u(t,x))-f_{\sqrt{2}\eta}(u(t,x))\bigr)
 \,dx\right\|_q
 \le C_{q,t}\|f\|_\infty\eta^{1/2}.
\end{equation}
\end{lemma}

\begin{proof}
Recall that $g_\eta=f_\eta-f_{\sqrt{2}\eta}$.
Since $\|g_\eta\|_\infty\le2\|f\|_\infty$ and
$|I|\le1$, it suffices to establish
\eqref{eq:one-scale} for all sufficiently small
$\eta>0$.

By Young's convolution inequality,
\begin{align*}
 \Lip(g_\eta)
 &\le\|g_\eta'\|_\infty\le\|f\|_\infty
 \left(
 \|\chi_\eta'\|_{L^1(\R)}
 +\|\chi_{\sqrt{2}\eta}'\|_{L^1(\R)}
 \right)
 \le C\eta^{-1}\|f\|_\infty,
\end{align*}
where the last inequality follows from the identity
$\|\chi_\eta'\|_{L^1(\R)}
=\eta^{-1}\|\chi_1'\|_{L^1(\R)}$.

Let $0<\delta<t/2$ and $\sqrt{\delta}\le\rho\le1$,
to be chosen below. By Minkowski's inequality, the
Lipschitz continuity of $g_\eta$,
Lemma~\ref{lem:freezing} and the fact that $|I|\le1$,
\begin{equation}\label{eq:smoothing-freezing-error}
 \begin{aligned}
 \left\|\int_I
 \bigl(g_\eta(u(t,x))-g_\eta(u_{\delta,\rho}(t,x))\bigr)
 \,dx\right\|_q
 &\le \Lip(g_\eta)
 \int_I\|u(t,x)-u_{\delta,\rho}(t,x)\|_q\,dx\\
 &\le C_{q,t}\|f\|_\infty\eta^{-1}
 \left(\delta^{1/2}
 +\delta^{1/4}e^{-\rho^2/(4\delta)}\right).
 \end{aligned}
\end{equation}

It therefore remains to estimate
\[
 H:=\int_I g_\eta(u_{\delta,\rho}(t,x))\,dx.
\]
With $\cF=\cG_W([0,t-\delta]\times\R)$, write
\[
 H=\E[H\mid\cF]+\bigl(H-\E[H\mid\cF]\bigr).
\]

\medskip
\noindent\textit{Conditional mean.} Given $\cF$,
$u_{\delta,\rho}(t,x)$ is Gaussian with mean $m_x$
and variance $a_x^2\vartheta_{\delta,\rho}$. Since $\chi_\lambda=p_{\lambda^2}$, the semigroup
property of the heat kernel gives, for every
$\lambda>0$ and $a_x\neq0$,
\begin{align*}
 \E[f_\lambda(u_{\delta,\rho}(t,x))\mid\cF]
 &=\int_\R f_\lambda(y)
 p_{a_x^2\vartheta_{\delta,\rho}}(m_x-y)\,dy\\
 &=(f_\lambda*p_{a_x^2\vartheta_{\delta,\rho}})(m_x)\\
 &=(f*p_{\lambda^2}*p_{a_x^2\vartheta_{\delta,\rho}})(m_x)\\
 &=(f*p_{a_x^2\vartheta_{\delta,\rho}+\lambda^2})(m_x).
\end{align*}
The resulting identity also holds when $a_x=0$,
in which case both sides equal $f_\lambda(m_x)$.
Taking $\lambda=\eta$ and $\lambda=\sqrt{2}\eta$
and setting
\[
 v_x:=a_x^2\vartheta_{\delta,\rho}+\eta^2,
\]
we obtain
\[
 \E[g_\eta(u_{\delta,\rho}(t,x))\mid\cF]
 =(f*p_{v_x})(m_x)-(f*p_{v_x+\eta^2})(m_x).
\]

It therefore suffices to estimate the difference
between two Gaussian densities whose variances
differ by $\eta^2$. For every $v>0$, we have $\partial_v p_v(z)
 =(z^2-v)/(2v^2)p_v(z)$. Since $\int_\R z^2p_v(z)\,dz=v$, it follows that
\[
 \|\partial_v p_v\|_{L^1(\R)}
 \le\frac{1}{2v^2}
 \int_\R(z^2+v)p_v(z)\,dz
 =\frac1v.
\]
Consequently, for every $v,h>0$,
\[
 \|p_v-p_{v+h}\|_{L^1(\R)}
 \le\int_v^{v+h}
 \|\partial_r p_r\|_{L^1(\R)}\,dr
 \le\frac hv.
\]
Applying this bound with $v=v_x$ and $h=\eta^2$,
we obtain, by Young's convolution inequality,
\begin{align*}
 \big|\E[g_\eta(u_{\delta,\rho}(t,x))\mid\cF]\big|
 &\le\|f\|_\infty
 \|p_{v_x}-p_{v_x+\eta^2}\|_{L^1(\R)}\le\|f\|_\infty
 \frac{\eta^2}{a_x^2\vartheta_{\delta,\rho}+\eta^2}.
\end{align*}

Lemma~\ref{lem:negative-moments} gives inverse moments of $\sigma(u(t,x))$ at a
fixed time. To obtain
an estimate with a constant independent of $\delta$, we
compare $a_x=\sigma(u(t-\delta,x))$ with $b_x:=\sigma(u(t,x))$. By the elementary inequality
$b_x^2\le2a_x^2+2|a_x-b_x|^2$, we have
\[
 \frac{\eta^2b_x^2}
 {a_x^2\vartheta_{\delta,\rho}+\eta^2}
 \le\frac{2\eta^2}{\vartheta_{\delta,\rho}}
 +2|a_x-b_x|^2.
\]
Since $\rho\ge\sqrt{\delta}$,
\eqref{eq:terminal-variance-lower} gives
$\vartheta_{\delta,\rho}\ge c\sqrt{\delta}$.
Moreover, by the Lipschitz continuity of $\sigma$
and \eqref{eq:heat-increments},
\[
 \|a_x-b_x\|_{4q}^2
 \le\Lip(\sigma)^2
 \|u(t-\delta,x)-u(t,x)\|_{4q}^2
 \le C_{q,t}\delta^{1/2}.
\]
By Lemma~\ref{lem:negative-moments}, $b_x\neq0$
almost surely and $\sup_{x\in\R}\||b_x|^{-2}\|_{2q}\le C_{q,t}$. Consequently, dividing by $b_x^2$ and applying
H\"older's inequality, we obtain
\begin{align*}
 \left\|
 \frac{\eta^2}{a_x^2\vartheta_{\delta,\rho}+\eta^2}
 \right\|_q
 &\le \||b_x|^{-2}\|_{2q}
 \left(
 \frac{2\eta^2}{\vartheta_{\delta,\rho}}
 +2\|a_x-b_x\|_{4q}^2
 \right)\le C_{q,t}
 \left(\frac{\eta^2}{\sqrt{\delta}}+\delta^{1/2}\right).
\end{align*}
We have thus proved the pointwise estimate
\begin{equation}\label{eq:conditional_mean}
 \sup_{x\in\R}
 \|\E[g_\eta(u_{\delta,\rho}(t,x))\mid\cF]\|_q
 \le C_{q,t}\|f\|_\infty
 \left(\frac{\eta^2}{\sqrt{\delta}}+\delta^{1/2}\right).
\end{equation}
By conditional Fubini, Minkowski's inequality, and $|I|\leq 1$,
\[
 \|\E[H\mid\cF]\|_q
 \le\int_I\|\E[g_\eta(u_{\delta,\rho}(t,x))\mid\cF]\|_q\,dx
 \le C_{q,t}\|f\|_\infty
 \left(\frac{\eta^2}{\sqrt{\delta}}+\delta^{1/2}\right).
\]

\medskip
\noindent\textit{Conditional fluctuations.}
To estimate the fluctuations around the conditional mean,
we exploit the finite-range dependence property of
$G_{\delta,\rho}$. Set
\[
 Y(x):=g_\eta(u_{\delta,\rho}(t,x))
 -\E[g_\eta(u_{\delta,\rho}(t,x))\mid\cF].
\]
Since $G_{\delta,\rho}$ is independent of $\cF$ and
$2\rho$-dependent, the field $Y$ is conditionally
centered and $2\rho$-dependent given $\cF$.
Moreover, since $\|g_\eta\|_\infty\le2\|f\|_\infty$,
we have $|Y(x)|\le4\|f\|_\infty$.

Write $I=[a,b]$. Partition $I$ into intervals of length $3\rho$,
shortening the last one if necessary. By a change of variables,
\begin{align*}
 H-\E[H\mid\cF]
 &=\int_I Y(x)\,dx=\sum_{\substack{j\ge0\\a+3j\rho<b}}
 \int_{a+3j\rho}^{(a+3(j+1)\rho)\wedge b}
 Y(x)\,dx\\
 &=\int_0^{3\rho}
 \sum_{\substack{j\ge0\\a+r+3j\rho\in I}}
 Y(a+r+3j\rho)\,dr.
\end{align*}
For each $r\in[0,3\rho]$ there are at most $1+|I|/(3\rho)$
points in the sum. They are at least $3\rho>2\rho$ apart,
so the summands are independent and centered given $\cF$.

Consequently, by Minkowski's inequality and the
Marcinkiewicz--Zygmund inequality applied conditionally
on $\cF$, we obtain
\begin{align}
 \|H-\E[H\mid\cF]\|_q
 &\le\int_0^{3\rho}
 \left\|
 \sum_{\substack{j\ge0\\a+r+3j\rho\in I}}
 Y(a+r+3j\rho)
 \right\|_q\,dr\notag\\
 &\le C_q\|f\|_\infty
 \int_0^{3\rho}
 \left(1+\frac{|I|}{3\rho}\right)^{1/2}dr\notag\\
 &\le C_q\|f\|_\infty\rho^{1/2},
 \label{eq:conditional_fluctuations}
\end{align}
where the last inequality follows from $|I|\le1$
and $\rho\le1$.

\medskip
\noindent\textit{Choice of the parameters.}
Combining \eqref{eq:smoothing-freezing-error},
\eqref{eq:conditional_mean} and
\eqref{eq:conditional_fluctuations}, we obtain
\begin{align*}
 &\left\|\int_I g_\eta(u(t,x))\,dx\right\|_q\le C_{q,t}\|f\|_\infty
 \left(
  \frac{\delta^{1/2}}{\eta}
 +\frac{\delta^{1/4}}{\eta}e^{-\rho^2/(4\delta)}
 +\frac{\eta^2}{\sqrt{\delta}}
 +\delta^{1/2}
 +\rho^{1/2}
 \right).
\end{align*}
Take $\delta=\eta^3$ and $\rho=\eta$. Then
$\delta^{1/2}/\eta=\eta^2/\sqrt{\delta}=\rho^{1/2}=\eta^{1/2}$.
For sufficiently small $\eta>0$, we have $\delta<t/2$ and
$\sqrt{\delta}\le\rho\le1$. The error from the spatial cutoff
is bounded, up to a constant, by
$\eta^{-1/4}e^{-1/(4\eta)}\le C\eta^{1/2}$. Hence
\[
 \left\|\int_I g_\eta(u(t,x))\,dx\right\|_q
 \le C_{q,t}\|f\|_\infty\eta^{1/2},
\]
which completes the proof.
\end{proof}

\begin{proof}[Proof of Theorem~\ref{thm:spatial-smoothing}]
Suppose first that $f$ is bounded and continuous.
By the telescoping identity \eqref{eq:telesc-decreasing},
Minkowski's inequality and Lemma~\ref{lem:one-scale},
\begin{align*}
 \left\|\int_I
 \bigl(f_{\eta_N}(u(t,x))-f_\eta(u(t,x))\bigr)\,dx
 \right\|_q&\le C_{q,t}\|f\|_\infty
 \sum_{j=1}^N\eta_j^{1/2}\\
 &\le C_{q,t}\|f\|_\infty\eta^{1/2}
 \sum_{j=1}^\infty2^{-j/4}
 \le C_{q,t}\|f\|_\infty\eta^{1/2}.
\end{align*}
Since $f$ is bounded and continuous,
$f_{\eta_N}(z)\to f(z)$ for every $z\in\R$.
Letting $N\to\infty$ and applying the dominated
convergence theorem, we obtain
\eqref{eq:spatial-smoothing} for bounded continuous
functions.

Now let $f$ be bounded and Borel measurable, and let
$\mu_t$ denote the law of $u(t,0)$. To pass to the
limit in both terms of \eqref{eq:spatial-smoothing},
we seek a sequence of bounded continuous functions
converging to $f$ both $\mu_t$-almost everywhere and
Lebesgue-almost everywhere. To this end, consider the finite Borel measure $\zeta(dz):=\mu_t(dz)+\chi_1(z)\,dz$. By the corollary to Lusin's theorem
\cite[Corollary to Theorem~2.24, p.~56]{Rud87},
there exist continuous functions $f_n$ satisfying
$\|f_n\|_\infty\le\|f\|_\infty$ such that
$f_n\to f$ $\zeta$-almost everywhere.
Since $\chi_1(z)>0$ for every $z\in\R$, every
$\zeta$-null set is both $\mu_t$-null and
Lebesgue-null.

By spatial stationarity, the $\mu_t$-almost everywhere
convergence implies that, for every $x\in\R$,
\[
 f_n(u(t,x))\longrightarrow f(u(t,x))
 \quad\text{a.s.}
\]
On the other hand, the Lebesgue-almost everywhere
convergence and the dominated convergence theorem give,
for every $z\in\R$,
\[
 (f_n)_\eta(z)
 =\int_\R f_n(y)\chi_\eta(z-y)\,dy
 \longrightarrow
 \int_\R f(y)\chi_\eta(z-y)\,dy
 =f_\eta(z).
\]
Since both $f_n$ and $(f_n)_\eta$ are uniformly
bounded by $\|f\|_\infty$, Minkowski's inequality
and the dominated convergence theorem give
\[
 \int_I(f_n-(f_n)_\eta)(u(t,x))\,dx
 \longrightarrow
 \int_I(f-f_\eta)(u(t,x))\,dx
 \quad\text{in }L^q(\Omega).
\]
Applying \eqref{eq:spatial-smoothing} to $f_n$ and
passing to the limit completes the proof.
\end{proof}
\subsection{Limiting variance and quantitative normal approximation}
\label{subsec:heat-clt}
We first establish the covariance decay estimate
\eqref{eq:heat-covariance-decay}. Throughout this
subsection, we will repeatedly use the elementary
inequality
\begin{equation}\label{eq:covariance-difference}
 |\Cov(A,B)-\Cov(A',B')|
 \le\|A-A'\|_2\|B\|_2+\|A'\|_2\|B-B'\|_2,
\end{equation}
which holds for all square-integrable random variables
$A,B,A',B'$ by bilinearity of the covariance and the
Cauchy--Schwarz inequality.

For Lipschitz observables, it suffices to approximate
$u(t,0)$ and $u(t,h)$ by solutions driven by the noise
restricted to disjoint intervals centered at $0$ and
$h$, respectively, with radii proportional to $|h|$.
The resulting approximations are independent, and
\eqref{eq:covariance-difference} together with
Lemma~\ref{lem:heat-locality} gives the desired
covariance decay. For merely measurable observables, we again resort
to mollification. Since we are now concerned with
the covariance at two spatial points, the spatial
smoothing estimate \eqref{eq:spatial-smoothing} does
not apply directly. The following lemma provides
the required estimate by adapting the argument of
Lemma~\ref{lem:one-scale}.

\begin{lemma}\label{lem:covariance-smoothing}
There exists a constant $C_t>0$ such that, for every
bounded continuous function $f:\R\to\R$, every
$\eta>0$ and every $|h|\ge1$,
\begin{align*}
 &\big|\Cov(f(u(t,0)),f(u(t,h)))-\Cov(f_\eta(u(t,0)),f_\eta(u(t,h)))\big|
 \le C_t\|f\|_\infty^2\eta^{1/2}.
\end{align*}
\end{lemma}

\begin{proof}
Fix $|h|\ge1$ and write
\[
 c(\eta):=\Cov(f_\eta(u(t,0)),f_\eta(u(t,h))).
\]
We first show that
\begin{equation}\label{eq:covariance-one-scale}
 |c(\eta)-c(\sqrt2\eta)|
 \le C_t\|f\|_\infty^2\eta^{1/2}.
\end{equation}
Since $|c(\eta)|\le\|f\|_\infty^2$, it suffices to
consider $\eta$ sufficiently small.

For $\eta$ small enough that $\eta^3<t/2$ and $2\eta<1$,
take $\delta=\eta^3$, $\rho=\eta$ and
$\cF=\cG_W([0,t-\delta]\times\R)$ as in
Lemma~\ref{lem:one-scale}. We use these same parameters
for both $\lambda=\eta$ and $\lambda=\sqrt2\eta$.

We estimate the error incurred by replacing the
solution with its frozen approximation. By
\eqref{eq:covariance-difference},
$\|f_\lambda\|_\infty\le\|f\|_\infty$,
$\Lip(f_\lambda)\le C\eta^{-1}\|f\|_\infty$
and \eqref{eq:localized-freeze-error},
\begin{equation}\label{eq:covariance-freezing}
 \begin{aligned}
 &\big|c(\lambda)
 -\Cov(f_\lambda(u_{\delta,\rho}(t,0)),
       f_\lambda(u_{\delta,\rho}(t,h)))\big|\\
 &\quad\le\|f\|_\infty
 \|f_\lambda(u(t,0))
 -f_\lambda(u_{\delta,\rho}(t,0))\|_2\\
 &\qquad+\|f\|_\infty
 \|f_\lambda(u(t,h))
 -f_\lambda(u_{\delta,\rho}(t,h))\|_2\\
 &\quad\le 2\|f\|_\infty\Lip(f_\lambda)
 \sup_{x\in\R}\|u(t,x)-u_{\delta,\rho}(t,x)\|_2\\
 &\quad\le C_t\|f\|_\infty^2\eta^{-1}
 \left(\delta^{1/2}
 +\delta^{1/4}e^{-\rho^2/(4\delta)}\right)\\
 &\quad\le C_t\|f\|_\infty^2\eta^{1/2}.
 \end{aligned}
\end{equation}

It remains to compare the two frozen covariances.
Since $|h|\ge1>2\rho$, the random variables
$u_{\delta,\rho}(t,0)$ and $u_{\delta,\rho}(t,h)$
are conditionally independent given $\cF$. Thus,
setting
\[
 P_\lambda(x):=
 \E[f_\lambda(u_{\delta,\rho}(t,x))\mid\cF],
\]
we have
\[
 \Cov(f_\lambda(u_{\delta,\rho}(t,0)),
      f_\lambda(u_{\delta,\rho}(t,h)))
 =\Cov(P_\lambda(0),P_\lambda(h)).
\]
Recall that $g_\eta=f_\eta-f_{\sqrt2\eta}$. Since $P_\eta(x)-P_{\sqrt2\eta}(x) = \mathbb E[g_\eta(u_{\delta,\rho}(t,x))|\cF]$,
\eqref{eq:conditional_mean} with $q=2$ gives
\begin{align*}
 \sup_{x\in\R}\|P_\eta(x)-P_{\sqrt2\eta}(x)\|_2
 &\le C_t\|f\|_\infty
 \left(\frac{\eta^2}{\sqrt{\delta}}+\delta^{1/2}\right)\le C_t\|f\|_\infty\eta^{1/2}.
\end{align*}
Since $|P_\lambda(x)|\le\|f\|_\infty$, another
application of \eqref{eq:covariance-difference} gives
\begin{equation}\label{eq:covariance-conditional-means}
 \begin{aligned}
 &|\Cov(P_\eta(0),P_\eta(h))
 -\Cov(P_{\sqrt2\eta}(0),P_{\sqrt2\eta}(h))|\\
 &\quad\le2\|f\|_\infty
 \sup_{x\in\R}\|P_\eta(x)-P_{\sqrt2\eta}(x)\|_2\le C_t\|f\|_\infty^2\eta^{1/2}.
 \end{aligned}
\end{equation}

We apply \eqref{eq:covariance-freezing} at $\lambda=\eta$ and
$\lambda=\sqrt2\eta$. The triangle inequality, with
\eqref{eq:covariance-conditional-means} for the difference
between the two frozen covariances, gives
\eqref{eq:covariance-one-scale}.

Finally, set $\eta_j=2^{-j/2}\eta$. Since
$\eta_{j-1}=\sqrt2\eta_j$, telescoping and
\eqref{eq:covariance-one-scale} give
\begin{align*}
 |c(\eta_N)-c(\eta)|
 &\le\sum_{j=1}^N|c(\eta_j)-c(\eta_{j-1})|\le C_t\|f\|_\infty^2
 \sum_{j=1}^N\eta_j^{1/2}
 \le C_t\|f\|_\infty^2\eta^{1/2}.
\end{align*}
Since $f$ is bounded and continuous, dominated
convergence gives
\[
c(\eta_N)\longrightarrow
 \Cov(f(u(t,0)),f(u(t,h)))
\]
as $N\to\infty$. This completes the proof.
\end{proof}
We first combine Lemmas~\ref{lem:heat-locality}
and~\ref{lem:covariance-smoothing} for bounded continuous
observables, then pass to general observables by approximation
in the law of $u(t,0)$.
\begin{lemma}\label{lem:heat-variance}
Let $u$ be the mild solution to \eqref{eq:she}.
Fix $t>0$ and let $\phi:\R\to\R$ be Borel measurable
with $\E|\phi(u(t,0))|^p<\infty$ for some $p>2$.
Then \eqref{eq:heat-covariance-decay} holds.
Consequently, $v_{t,\phi}$ exists and is given by
\eqref{eq:limiting-variance}, where the integral
converges absolutely.
\end{lemma}
\begin{proof}
Suppose first that $f:\R\to\R$ is bounded and continuous.
Fix $|h|\ge1$, set $r=|h|/3$ and let $D_x=[x-r,x+r]$
for $x\in\{0,h\}$. Since $D_0$ and $D_h$ are disjoint,
Lemma~\ref{lem:heat-locality} implies that
$u^{D_0}(t,0)$ and $u^{D_h}(t,h)$ are independent.
Consequently,
\[
 \Cov(f_\eta(u^{D_0}(t,0)),f_\eta(u^{D_h}(t,h)))=0.
\]
Subtracting this covariance and applying
\eqref{eq:covariance-difference} and
\eqref{eq:heat-localization}, we obtain
\begin{align*}
 \big|\Cov(f_\eta(u(t,0)),f_\eta(u(t,h)))\big|&\le 2\|f\|_\infty\Lip(f_\eta)
 \max_{x\in\{0,h\}}\|u(t,x)-u^{D_x}(t,x)\|_2\\
 &\le C_t\|f\|_\infty^2\eta^{-1}e^{-h^2/(18t)},
\end{align*}
where we used $\Lip(f_\eta)\le C\eta^{-1}\|f\|_\infty$.
Combining this estimate with
Lemma~\ref{lem:covariance-smoothing}, we obtain
\[
 \big|\Cov(f(u(t,0)),f(u(t,h)))\big|
 \le C_t\|f\|_\infty^2
 \left(\eta^{1/2}+\eta^{-1}e^{-h^2/(18t)}\right).
\]
Taking $\eta=e^{-h^2/(27t)}$ gives
\begin{equation}\label{eq:bounded-covariance-decay}
 \big|\Cov(f(u(t,0)),f(u(t,h)))\big|
 \le C_t\|f\|_\infty^2e^{-h^2/(54t)}.
\end{equation}

Now let $\phi$ satisfy the assumptions of the lemma
and denote by $\mu_t$ the law of $u(t,0)$.
For $M\ge1$, set $\phi_M=(-M)\vee(\phi\wedge M)$.
By the density of bounded continuous functions in
$L^2(\mu_t)$ and the fact that $|\phi_M|\le M$,
we may choose a continuous function $f_M$ such that $\|f_M\|_\infty\le M$ and $\|\phi_M-f_M\|_{L^2(\mu_t)}\le M^{-(p-2)/2}$.
 Since $|\phi-\phi_M|^2\le M^{2-p}|\phi|^p$, we obtain
\begin{align*}
 \|\phi-f_M\|_{L^2(\mu_t)}
 &\le\|\phi-\phi_M\|_{L^2(\mu_t)}
     +\|\phi_M-f_M\|_{L^2(\mu_t)}\\
 &\le M^{-(p-2)/2}
 \left(\bigl(\E|\phi(u(t,0))|^p\bigr)^{1/2}+1\right).
\end{align*}
Also, $\sup_{M\geq 1}\|f_M\|_{L^2(\mu_t)}\le\|\phi\|_{L^2(\mu_t)}+1<\infty$.

Applying \eqref{eq:covariance-difference} with
$A=\phi(u(t,0))$, $B=\phi(u(t,h))$,
$A'=f_M(u(t,0))$ and $B'=f_M(u(t,h))$,
we obtain by spatial stationarity the uniform estimate
\begin{equation}\label{eq:covariance-approximation}
 \begin{aligned}
 &\sup_{h\in\R}
 \big|\Cov(\phi(u(t,0)),\phi(u(t,h)))
 -\Cov(f_M(u(t,0)),f_M(u(t,h)))\big|\\
 &\quad\le
 \bigl(\|\phi\|_{L^2(\mu_t)}+\|f_M\|_{L^2(\mu_t)}\bigr)
 \|\phi-f_M\|_{L^2(\mu_t)}
 \le CM^{-(p-2)/2}.
 \end{aligned}
\end{equation}
Hence, by \eqref{eq:bounded-covariance-decay},
for every $|h|\ge1$,
\[
 \big|\Cov(\phi(u(t,0)),\phi(u(t,h)))\big|
 \le C\left(M^2e^{-h^2/(54t)}+M^{-(p-2)/2}\right).
\]
Taking $M=e^{h^2/(216t)}$ and recalling that $p>2$,
we obtain \eqref{eq:heat-covariance-decay} for $|h|\ge1$. For $|h|<1$, the same estimate holds upon enlarging
$C$, since the absolute value of the covariance is
bounded by $\Var(\phi(u(t,0)))$.

As in the proof of Lemma~\ref{lem:wave-variance},
Fubini's theorem and spatial stationarity give
\eqref{eq:stationary-variance} and the proof is concluded by taking $R\to\infty$ and applying dominated convergence.
\end{proof}

\begin{proof}[Proof of Theorem~\ref{thm:she}]
Since $v_{t,\phi}>0$, Lemma~\ref{lem:heat-variance} gives
$\sigma_{R,\phi}^2(t)\ge Rv_{t,\phi}$ for all sufficiently
large $R$. To apply \eqref{eq:resampling-clt}, we estimate
the effect of resampling the noise on a single spatial strip.
The assumption $p>4$ in \eqref{eq:heat-moment} allows us
to use Proposition~\ref{prop:block-approximation} with $q=4$.

For $j\in\Z$, let $J_j=[j,j+1)$. Set $n=\lceil2R\rceil$
and $I_i=J_i\cap[0,2R]$ for $i=0,\ldots,n-1$.
By spatial stationarity,
\[
 F_R^\phi(t)\overset{\mathrm{law}}{=}
 \sum_{i=0}^{n-1}X(I_i).
\]
Let $W_j$ be the restriction of $W$ to the strip
$S_j=[0,t]\times J_j$, that is,
$W_j=(W(A))_{A\in\mathcal B(S_j)}$. The strips are disjoint,
so the random elements $W_j$ are independent.

By \eqref{eq:blocks}, $X^{(r)}(I_i)$ has a version depending
only on the $W_k$ for which $J_k$ meets $I_i^{+r}$.
For instance, if $I_i=J_i$ and $r$ is an integer, then,
up to null sets,
\[
 X^{(r)}(J_i)=\E[X(J_i)\mid W_{i-r},\ldots,W_{i+r}].
\]
Since $X^{(r)}(I_i)\to X(I_i)$ in $L^2(\Omega)$ by
\eqref{eq:block-approximation}, $X(I_i)$ also admits a
version that is a measurable functional of
$\mathbf W=(W_j)_{j\in\Z}$.

If $\dist(I_i,J_j)>r\ge1$, replacing $W_j$ by an independent
copy leaves $X^{(r)}(I_i)$ unchanged. Consequently,
\[
 \begin{aligned}
 \|D_jX(I_i)\|_4
 &=\|D_j(X(I_i)-X^{(r)}(I_i))\|_4\le2\|X(I_i)-X^{(r)}(I_i)\|_4
 \le Ce^{-cr^2},
 \end{aligned}
\]
where the first inequality follows from the triangle
inequality and the fact that resampling preserves
the law of $\mathbf W$, and the second from
\eqref{eq:block-approximation} with $q=4$.

For $|j-i|\ge3$, we may take $r=|j-i|/2$, since
\[
 \dist(I_i,J_j)\ge |j-i|-1>|j-i|/2.
\]
Thus,
\[
 \|D_jX(I_i)\|_4\le Ce^{-c|j-i|^2/4}.
\]
For $|j-i|<3$, the same bound follows upon enlarging
$C$, since $\|D_jX(I_i)\|_4\le2\|X(I_i)\|_4$
and \eqref{eq:heat-block-moments} holds with $q=4$.

This Gaussian bound implies \eqref{eq:resampling-decay}
for every $\alpha>2$, with constants independent of $R$,
$i$ and $j$. Applying \eqref{eq:resampling-clt} therefore gives
\[
 \dKol\left(
 \frac{F_R^\phi(t)}{\sigma_{R,\phi}(t)},\cN(0,1)
 \right)
 \le C\frac{n^{1/2}}{\sigma_{R,\phi}^2(t)}
 \le CR^{-1/2}.
\]
\end{proof}

\begin{proof}[Proof of the bound in Remark~\ref{rem:heat-weaker-moments}]
Suppose that $\E|\phi(u(t,0))|^p<\infty$ for some
$2<p\le4$ and that $v_{t,\phi}>0$. We approximate all
blocks using a common radius $r$. The resulting sum has
a finite range of dependence, so we can apply
\eqref{eq:chen-shao} with $s=\min\{p,3\}$.

With $n$ and $I_i$ as in the proof of Theorem~\ref{thm:she},
put
\[
 S=\sum_{i=0}^{n-1}X(I_i),\quad S^{(r)}=\sum_{i=0}^{n-1}X^{(r)}(I_i),
 \qquad \tau=\|S\|_2,\quad \tau_r=\|S^{(r)}\|_2.
\]
To make the total $L^2(\Omega)$ error at most $C/n$, choose $r=(2c^{-1}\log n)^{1/2}$ with $c$ from \eqref{eq:block-approximation} for $q=2$. Then $r\ge1$ for large $n$ and \[  |\tau-\tau_r|\le\|S-S^{(r)}\|_2\le Cne^{-cr^2}=C/n. \]
Since $n=\lceil2R\rceil$, Lemma~\ref{lem:heat-variance}
gives $\tau^2=\sigma_{R,\phi}^2(t)\ge cn$ for all sufficiently
large $R$. The bound $\tau_r\ge\tau-C/n$ then implies
$\tau_r^2\ge c'n$ for all sufficiently large $R$. Set $m_r:=\lfloor2r\rfloor+1$. If $|i-j|>m_r$, then
$\dist(I_i,I_j)\ge |i-j|-1>2r$. Thus subfamilies with
index sets at distance greater than $m_r$ depend on the
noise in disjoint regions. Hence $(X^{(r)}(I_i))_{i=0}^{n-1}$
is $m_r$-dependent. Its terms are centered and have uniformly
bounded $p$th moments by \eqref{eq:heat-block-moments}.
Applying \eqref{eq:chen-shao} with $s:=\min\{p,3\}$, we obtain
\begin{align*}
 \dKol\left(\frac{S^{(r)}}{\tau_r},\cN(0,1)\right)
 &\le C(1+r)^{s-1}n^{1-\frac{s}{2}}\le Cn^{1-\frac{s}{2}}(\log n)^{(s-1)/2}.
\end{align*}
Now, by the triangle and reverse triangle
inequalities,
\[
 \left\|\frac{S}{\tau}-\frac{S^{(r)}}{\tau_r}\right\|_2
 \le\frac{\|S-S^{(r)}\|_2+|\tau-\tau_r|}{\tau}
 \le Cn^{-3/2}.
\]
Consequently, by Chebyshev's inequality and the
boundedness of the standard Gaussian density,
\begin{align*}
 \dKol\left(\frac{S}{\tau},\cN(0,1)\right)
 &\le
 \dKol\left(\frac{S^{(r)}}{\tau_r},\cN(0,1)\right)
 +Cn^{-1}+\PP\left(
 \left|\frac{S}{\tau}-\frac{S^{(r)}}{\tau_r}\right|
 >n^{-1}
 \right)\\
 &\le Cn^{1-\frac{s}{2}}(\log n)^{(s-1)/2}
 +Cn^{-1}
 +n^2\left\|\frac{S}{\tau}
 -\frac{S^{(r)}}{\tau_r}\right\|_2^2\\
 &\le Cn^{1-\frac{s}{2}}(\log n)^{(s-1)/2}.
\end{align*}
Since $n=\lceil2R\rceil$, this proves \eqref{eq:she-weaker-moment}.

\end{proof}

\noindent\textit{Association and positivity of the
limiting variance for monotone observables.}
By Lemma~\ref{lem:heat-variance}, to prove
Corollary~\ref{cor:heat-monotone} it suffices to show
that
\[
 \Cov\bigl(\phi(u(t,0)),\phi(u(t,h))\bigr)\ge0
 \qquad\text{for every }h\in\R,
\]
with strict inequality for all sufficiently small $|h|$.

Recall that a random field is \emph{associated} if,
for every finite collection $Z_1,\ldots,Z_n$ of its
coordinates and every pair of coordinatewise
nondecreasing Borel functions $f,g:\R^n\to\R$,
\[
 \Cov(f(Z_1,\ldots,Z_n),g(Z_1,\ldots,Z_n))\ge0,
\]
provided that both random variables are square
integrable (see \cite[Definitions~A.1 and~A.3]{CKNP23}).
In particular, for every monotone function $\phi$, $\Cov(\phi(Z_i),\phi(Z_j))\ge0$ whenever both random variables are square integrable. Indeed, if $\phi$ is nonincreasing, we apply the
definition to $-\phi$.

By \cite[Theorem~A.4]{CKNP23}, the solution to
\eqref{eq:she} is associated provided that
\begin{equation}\label{eq:association-condition}
 \PP\bigl(\sigma(u(s,x))\sigma(u(t,y))\ge0\bigr)=1
\end{equation}
for every $s,t>0$ and $x,y\in\R$.
The coefficient $\sigma$ may change sign on $\R$.
To verify \eqref{eq:association-condition}, we need to
determine its sign only at values taken by the solution.

\begin{proof}[Proof of Corollary~\ref{cor:heat-monotone}]
Let $J$ be the largest open interval containing $1$ on
which $\sigma$ does not vanish. At every finite endpoint
$a$ of $J$ we have $\sigma(a)=0$. Hence the solution $u^a$
of \eqref{eq:auxiliary-she} with initial condition $a$ is
identically equal to $a$. By the comparison property
\eqref{eq:solution-ordering} in Appendix \ref{app:inverse}
and spatial stationarity, $u(t,x)>a$ almost surely if $a$
is the left endpoint and $u(t,x)<a$ almost surely if $a$
is the right endpoint. Thus
\[
 \PP(u(t,x)\in J)=1\qquad\text{for every }t>0,\ x\in\R.
\]
For each fixed pair $(s,x),(t,y)$, both solution values
therefore belong to $J$ with probability one.
Since $\sigma$ has constant sign on $J$, this proves
\eqref{eq:association-condition}. By association and
the monotonicity of $\phi$,
\[
 \Cov\bigl(\phi(u(t,0)),\phi(u(t,h))\bigr)\ge0
 \qquad\text{for every }h\in\R.
\]
For every bounded continuous function $f$,
\eqref{eq:heat-increments} implies that
$h\mapsto f(u(t,h))$ is continuous in $L^2(\Omega)$.
Hence, by \eqref{eq:covariance-difference}, the function
\[
 h\longmapsto\Cov(f(u(t,0)),f(u(t,h)))
\]
is continuous. By \eqref{eq:covariance-approximation},
the same holds for $\phi$, since a uniform limit
of continuous functions is continuous.
Since the covariance at zero is
$\Var(\phi(u(t,0)))>0$, it is strictly positive
in a neighborhood of zero. Together with its
nonnegativity on $\R$, this yields $v_{t,\phi}>0$
by Lemma~\ref{lem:heat-variance}.
\end{proof}
\appendix
\section{Inverse moments of the noise coefficient}
\label{app:inverse}

In Lemma~\ref{lem:one-scale} we used the following estimate
to bound the conditional mean.

\begin{lemma}\label{lem:negative-moments}
Let $u$ be the solution to \eqref{eq:she}. For every
$t>0$ and $q>0$,
\begin{equation}\label{eq:negative-moments}
 \sup_{x\in\R}\E[|\sigma(u(t,x))|^{-q}]<\infty.
\end{equation}
\end{lemma}

To prove it, we apply the negative-moment estimate of Chen, Hu, and Nualart
\cite[Theorem~1.5]{CHN21} to the normalized difference of two
solutions with different initial conditions.

For each $a\in\R$, let $u^a$ denote the mild solution to
\begin{equation}\label{eq:auxiliary-she}
 \begin{cases}
 \displaystyle
 \partial_s u^a(s,x)
 =\frac12\partial_x^2u^a(s,x)
 +\sigma(u^a(s,x))\dot W(s,x),\\
 u^a(0,x)=a,
 \end{cases}
\end{equation}
driven by the same white noise as $u$. In particular,
$u=u^1$.

For $a<b$, consider the normalized difference
\[
 V^{a,b}(s,x):=\frac{u^b(s,x)-u^a(s,x)}{b-a}.
\]
Subtracting the mild formulations of $u^a$ and $u^b$,
we see that $V^{a,b}$ is a mild solution to
\begin{equation*}
 \begin{cases}
 \displaystyle
 \partial_s V^{a,b}(s,x)
 =\frac12\partial_x^2V^{a,b}(s,x)
 +A^{a,b}(s,x)V^{a,b}(s,x)\dot W(s,x),\\
 V^{a,b}(0,x)=1,
 \end{cases}
\end{equation*}
where
\[
 A^{a,b}(s,x):=
 \begin{cases}
 \displaystyle
 \frac{\sigma(u^b(s,x))-\sigma(u^a(s,x))}
 {u^b(s,x)-u^a(s,x)},
 &u^b(s,x)\ne u^a(s,x),\\[6pt]
 0,&u^b(s,x)=u^a(s,x).
 \end{cases}
\]
By construction, $A^{a,b}$ is predictable and,
by the Lipschitz continuity of $\sigma$, $
 |A^{a,b}(s,x)|\le\Lip(\sigma)$.

To match the normalization in \cite[Theorem~1.5]{CHN21},
set $\widetilde V(s,x):=V^{a,b}(2s,x)$ and define the
space-time white noise $\widetilde W$ by
\[
 \widetilde W([0,s]\times B)
 :=2^{-1/2}W([0,2s]\times B)
\]
for Borel sets $B\subseteq\R$ of finite Lebesgue measure.
Then $\widetilde V$ satisfies \cite[Eq. (1.9)]{CHN21}
with $\alpha=2$, $\delta=0$, initial measure $\mu(dx)=dx$,
$\sigma(s,x,z)=z$ and $H(s,x)=\sqrt{2}A^{a,b}(2s,x)$.
The field $H$ is bounded and predictable for the time-changed
filtration. Applying \cite[Theorem~1.5, (1.11)--(1.12)]{CHN21}
at time $t/2$ with $K=\{0\}$, we obtain, for $m>0$, 
\[
 \PP(V^{a,b}(t,0)>0)=1,
 \qquad
 \E[V^{a,b}(t,0)^{-m}]<\infty.
\]
Recalling the definition of $V^{a,b}$, we conclude that,
for every $a<b$ and $t>0$,
\begin{equation}\label{eq:solution-ordering}
 u^a(t,0)<u^b(t,0)
 \qquad\text{almost surely},
\end{equation}
and for $m>0$,
\begin{equation}\label{eq:solution-difference-inverse}
 \E[(u^b(t,0)-u^a(t,0))^{-m}]<\infty.
\end{equation}

\begin{proof}[Proof of Lemma~\ref{lem:negative-moments}]
Fix $t>0$ and $q>0$, and let $L=\Lip(\sigma)$.
By spatial stationarity, it suffices to establish
$\E[|\sigma(u(t,0))|^{-q}]<\infty$.
The case $L=0$ is immediate, so we assume $L>0$.

\medskip
\noindent\textit{Step 1: Reduction to barrier probabilities.}
We eventually want to show that, for every $m\ge2$,
there exists a constant $C_{m,t,\sigma}>0$ such that whenever $0<\varepsilon<|\sigma(1)|/2$
\begin{equation}\label{eq:coefficient-small-ball}
 \PP(|\sigma(u(t,0))|\le\varepsilon)
 \le C_{m,t,\sigma}\varepsilon^m.
\end{equation}

Fix $0<\varepsilon<|\sigma(1)|/2$ and let
$(a_-,a_+)$ be the connected component of the open set
\[
 \{z\in\R:|\sigma(z)|>\varepsilon\}
\]
containing $1$. Since $|\sigma(z)|>\varepsilon$ for
every $z\in(a_-,a_+)$, we have
\begin{equation}\label{eq:barrier-inclusion}
 \{|\sigma(u(t,0))|\le\varepsilon\}
 \subseteq
 \{u(t,0)\le a_-\}\cup\{u(t,0)\ge a_+\},
\end{equation}
where the corresponding event is omitted if an
endpoint is infinite. By continuity of $\sigma$,
every finite endpoint $a$ of $(a_-,a_+)$ satisfies
$|\sigma(a)|=\varepsilon$. Moreover, by the Lipschitz continuity of $\sigma$,
\[
 |a-1|
 \ge\frac{|\sigma(1)-\sigma(a)|}{L}
 \ge\frac{|\sigma(1)|-\varepsilon}{L}
 \ge\frac{|\sigma(1)|}{2L}=:d>0.
\]
Thus $a_-\le1-d$ and $a_+\ge1+d$ whenever the respective
endpoints are finite. Since the endpoints depend on $\varepsilon$,
we use \eqref{eq:barrier-inclusion} with the following bounds,
uniform in $a$ for each $m\ge2$,
\begin{equation}\label{eq:barrier-probability}
 \begin{aligned}
 \PP(u(t,0)\ge a)
 &\le C_{m,t,\sigma}|\sigma(a)|^m,
 &&a\ge1+d,\\
 \PP(u(t,0)\le a)
 &\le C_{m,t,\sigma}|\sigma(a)|^m,
 &&a\le1-d.
 \end{aligned}
\end{equation}

\noindent\textit{Step 2: A moment estimate for $u^a(t,0)-a$.}
For $\sigma(a)\ne0$, set
\[
 Y^a(s,x):=\frac{u^a(s,x)-a}{\sigma(a)}.
\]
Then $Y^a$ solves the stochastic heat equation with
zero initial condition and noise coefficient $\rho_a(z):=\sigma(a+\sigma(a)z)/\sigma(a)$. Since $\rho_a(0)=1$ and $\Lip(\rho_a)\le L$, we have
$|\rho_a(z)|\le1+L|z|$ for every $z\in\R$.
Thus, assumption $(\mathbf H_{\mathbf L})$ of
\cite{DS26} is satisfied with constants independent
of $a$. By \cite[Theorem~4.3.1]{DS26}, for every $m\ge2$,
\[
 \sup_{x\in\R}\|Y^a(t,x)\|_m\le C_{m,t,L}.
\]
By the definition of $Y^a$, we obtain
\begin{equation}\label{eq:initial-level-moment}
 \|u^a(t,0)-a\|_m
 \le C_{m,t,L}|\sigma(a)|.
\end{equation}
When $\sigma(a)=0$, the same estimate holds since $u^a\equiv a$.

\medskip
\noindent\textit{Step 3: Estimate of the barrier probabilities.}
Fix $m\ge2$ and consider the two solution differences
\[
 D_+:=u^{1+d}(t,0)-u(t,0),
 \qquad
 D_-:=u(t,0)-u^{1-d}(t,0).
\]
By \eqref{eq:solution-ordering} and
\eqref{eq:solution-difference-inverse}, both
$D_+$ and $D_-$ are almost surely positive and
have finite negative moments of all orders.

Fix $a\ge1+d$. By \eqref{eq:solution-ordering},
we have $u^a(t,0)\ge u^{1+d}(t,0)$ almost surely.
Hence, on the event $\{u(t,0)\ge a\}$,
\[
 D_+
 \le u^a(t,0)-u(t,0)
 \le u^a(t,0)-a.
\]
Therefore,
\[
 \ind_{\{u(t,0)\ge a\}}
 \le \frac{|u^a(t,0)-a|^m}{D_+^m}.
\]
Taking expectations and applying H\"older's inequality
and \eqref{eq:initial-level-moment}, we obtain
\[
 \begin{aligned}
 \PP(u(t,0)\ge a)
 &\le\E\left[
 \frac{|u^a(t,0)-a|^m}{D_+^m}
 \right]\le\|u^a(t,0)-a\|_{2m}^m
 \|D_+^{-1}\|_{2m}^m\le C_{m,t,\sigma}|\sigma(a)|^m.
 \end{aligned}
\]
Similarly, for $a\le1-d$, we have
$u^a(t,0)\le u^{1-d}(t,0)$ almost surely.
Thus, on the event $\{u(t,0)\le a\}$,
\[
 D_-
 \le u(t,0)-u^a(t,0)
 \le a-u^a(t,0).
\]
Repeating the preceding argument with $D_-$ in place
of $D_+$ gives
\[
 \PP(u(t,0)\le a)
 \le C_{m,t,\sigma}|\sigma(a)|^m.
\]
This proves \eqref{eq:barrier-probability}.

At each finite endpoint $a$ of $(a_-,a_+)$ we have
$|\sigma(a)|=\varepsilon$. Applying \eqref{eq:barrier-probability}
at these endpoints in \eqref{eq:barrier-inclusion} gives
\[
 \PP(|\sigma(u(t,0))|\le\varepsilon)
 \le C_{m,t,\sigma}\varepsilon^m,
\]
as required in \eqref{eq:coefficient-small-ball}. Finally, choosing
$m>\max\{2,q\}$ gives
\[
 \begin{aligned}
 \E[|\sigma(u(t,0))|^{-q}]
 &=q\int_0^\infty
 \varepsilon^{-q-1}
 \PP(|\sigma(u(t,0))|<\varepsilon)\,d\varepsilon\\
 &\le qC_{m,t,\sigma}
 \int_0^{|\sigma(1)|/2}
 \varepsilon^{m-q-1}\,d\varepsilon
 +\left(\frac{|\sigma(1)|}{2}\right)^{-q}<\infty.
 \end{aligned}
\]
\end{proof}

\section*{Acknowledgments}

We thank Professor Guangqu Zheng for carefully reading
previous versions of the manuscript and for comments
that improved the exposition of our paper.

\section*{Statement on AI use}

We developed the mathematical arguments and proofs in the initial version of this manuscript independently, using AI tools only for bibliographic searches. After completing the first draft, we also used these tools to review our
arguments and improve the exposition of the paper. In particular, we
incorporated the following suggestions concerning the
stochastic heat equation. \textbf{(1)} We optimized the
parameter in the spatial weight in the proof of
Lemma~\ref{lem:heat-locality} to strengthen the original
exponential localization bound to the Gaussian bound
\eqref{eq:heat-localization}. \textbf{(2)} We combined
the freezing of the noise coefficient with a spatial
restriction of the terminal stochastic convolution, as
in \eqref{eq:localized-frozen}. This allowed us to
estimate the conditional fluctuations in the proof of
Lemma~\ref{lem:one-scale} by exploiting finite-range
dependence instead of using our original, more involved
argument based on It\^o's formula. \textbf{(3)} We
simplified the proof of the inverse-moment estimate in
Appendix \ref{app:inverse} by replacing our
original argument, which was based on a perturbation of the noise coefficient, with a
comparison of solutions with different initial conditions
driven by the same noise.

We are fully responsible for the content and correctness
of the manuscript.

\end{document}